\documentclass[11pt]{article}
\usepackage{arxiv}
\usepackage[T1]{fontenc}
\usepackage{amsmath}
\usepackage{amsthm}
\usepackage{newtxtext}
\usepackage[varvw]{newtxmath}
\usepackage{graphicx}
\usepackage{algorithm}
\usepackage{algpseudocode}
\usepackage{enumitem}
\usepackage{authblk}
\usepackage[dvipsnames]{xcolor}
\usepackage[colorlinks=true, linkcolor=NavyBlue, citecolor=NavyBlue, urlcolor=NavyBlue]{hyperref}

\newcommand{\algeq}[1]{\hfill\refstepcounter{equation}\textup{(\theequation)}\label{#1}}
\newcommand{\norm}[1]{\left\| #1 \right\|}
\newcommand{\prox}[1]{\operatorname{prox}_{#1}}
\newcommand{\R}{\mathbb{R}}
\newcommand{\bR}{\bar{\mathbb{R}}}
\newcommand{\N}{\mathbb{N}}
\newcommand{\No}{\mathbb{N}_{0}}
\newcommand{\e}{\mathscr{E}}
\newcommand{\la}{\mathscr{L}}
\newcommand{\cte}{\omega}
\newcommand{\g}{\mathscr{G}}
\newcommand{\bx}{\bar{x}}
\newcommand{\bxi}{\bar{\xi}}
\newcommand{\bruit}{\varepsilon}
\newcommand{\dom}{\operatorname{dom}}
\newcommand{\crit}{\operatorname{crit}}
\newcommand{\id}{\operatorname{Id}}

\theoremstyle{plain}
\newtheorem{theorem}{Theorem}
\newtheorem{lemma}{Lemma}
\newtheorem{proposition}{Proposition}
\newtheorem{definition}{Definition}
\newtheorem{assumption}{Assumption}
\theoremstyle{remark}
\newtheorem{remark}{Remark}
\newtheorem{property}{Property}

\title{On the Chambolle--Pock method for weakly convex-strongly concave problems}
\author{Guido Tapia-Riera\thanks{Corresponding author: \texttt{guido-samuel.tapia-riera@math.u-bordeaux.fr}}}
\author{Camille Castera}
\author{Nicolas Papadakis}
\affil{Univ. Bordeaux, CNRS, Bordeaux INP, IMB, UMR 5251, F-33400 Talence, France}

\begin{document}

\maketitle

\begin{abstract}
		In this paper, we study the Chambolle--Pock method with dual extrapolation and primal relaxation for weakly convex--strongly concave min--max problems. Using a Lyapunov analysis, we derive new conditions on the primal and dual step sizes that accommodate any nonnegative value of the extrapolation parameter. When the primal relaxation parameter is one and the primal objective is semi-algebraic, we prove that every bounded sequence of primal iterates converges to a critical point of the primal objective. For relaxation parameters strictly between zero and one, the same step-size conditions ensure that every cluster point of the primal iterates is a critical point of that primal objective. We apply these results to imaging inverse problems formulated as the minimization of the sum of a convex data-fidelity term and a weakly convex regularization term. In the Plug-and-Play setting where the proximal operator of the regularization is replaced by a learned image denoiser, we show that any positive weight on the data-fidelity term is admissible when the relaxation parameter is chosen sufficiently small.

	\end{abstract}

	\section{Introduction}
	In this manuscript, we address composite optimization problems of the form
	\begin{equation}\label{eq:min_pb}
		\min_{x \in \R^d} \ \Phi(x), \quad \text{with }\ \Phi(x) = g(x) + f(Ax),
	\end{equation}
	where $g: \R^d \to \bar{\R}:= (-\infty, +\infty]$ is proper, lower semicontinuous
	(l.s.c.), and $\rho$-weakly convex, $f: \R^n \to \R$ is proper, l.s.c., convex and
	differentiable with $1/\mu$-Lipschitz continuous gradient ($\mu>0$),
	and $A: \R^d \to \R^n$ is a linear operator.
	We tackle~\eqref{eq:min_pb} through a min-max reformulation, obtained by dualizing $f$:
	\begin{equation}\label{eq:minmax_pb}
		\min_{x \in \R^d} \max_{y \in \R^n} \ \la(x,y), \quad \text{with }\ \la(x,y) =  g(x) + \langle Ax, y \rangle - f^*(y),
	\end{equation}
	where $f^*$ denotes the convex conjugate of $f$, which is $\mu$-strongly convex since
	$\nabla f$ is $1/\mu$-Lipschitz continuous.

	To address~\eqref{eq:minmax_pb} we study a Chambolle-Pock (CP) method~\cite{chambolle2011first} detailed in Algorithm~\ref{alg:cp}, it is a specific instance of the family of Primal-Dual Hybrid Gradient methods.
	It involves proximal operators, for a proper l.s.c. function $h$ this operator is defined for all $u\in\R^d$ by $\prox{h}(u) \in \operatorname{argmin}_{v \in \R^d} \left( h(v) + \frac{1}{2} \norm{v-u}^2 \right)$.

	\begin{algorithm}[t]
		\caption{Chambolle--Pock with dual extrapolation and primal relaxation}
		\label{alg:cp}
		\begin{subequations}
			\begin{algorithmic}[1]
				\Require $x^0\in \dom(g),\ y^0\in\R^n$, step-sizes $\tau,\sigma>0$,\, $\theta\geq0$,\, $0<\alpha\leq 1$
				\For{$k = 0,1,2,\dots$}
				\State $y^{k+1} = \prox{\sigma f^*}\left( y^k + \sigma A x^{k} \right)$
				\algeq{eq:cp_dual}
				\State $y^{k+1}_{\theta} = y^{k+1} + \theta\left(y^{k+1}-y^k\right)$
				\algeq{eq:cp_extrap}
				\State $\bar{x}^{k} \in \prox{\tau g}\left( x^k - \tau A^T y^{k+1}_{\theta} \right)$
				\algeq{eq:cp_primal}
				\State $x^{k+1} = x^{k} + \alpha\left(\bar{x}^{k}-x^k\right)$
				\algeq{eq:cp_relax}
				\EndFor
			\end{algorithmic}
		\end{subequations}
	\end{algorithm}

	The CP method we propose to study performs an extrapolation step with parameter $\theta\geq 0$ on the dual variable $y$, and a relaxation step with parameter $0<\alpha\leq 1$ on the primal variable $x$ (see steps \eqref{eq:cp_extrap} and \eqref{eq:cp_relax} in Algorithm~\ref{alg:cp}).
	Convergence to saddle points of~\eqref{eq:minmax_pb} has originally been shown~\cite{chambolle2011first} for $\theta=1$ in the convex-concave setting (\emph{i.e.}, when $g$ is convex), when $\alpha=1$ and under the condition $\tau \sigma \norm{A}^2 < 1$ on the step-sizes $\tau$ and $\sigma$.
	Several works have then been devoted to improving this step-size rule, for example, \cite{banert2026chambollepock} improves this rule to $\tau\sigma \norm{A}^2 < 4/(1+2\theta)$ for any $\theta > 1/2$, with further recent improvements in \cite{upadhyaya2026chambollepock,WuMa2026} for different values of $\theta$.

	This paper focuses on the nonconvex setting, motivated by modern applications such as Plug-and-Play methods in imaging, which replace the proximal operator $\prox{g}$ of the regularizer by a learned denoiser~\cite{hurault2024convergent,shumaylov2024weakly} (a neural network). Other applications include the replacement of $\ell_1$ norm regularizations by nonconvex sparsity penalties such as minimax concave penalty and smoothly clipped absolute deviation as they do not bias large coefficients~\cite{zhang2010nearly,fan2001variable}. In all these applications the resulting regularizer $g$ is nonconvex but weakly convex (see Definition~\ref{def:convexity}). This motivates the study
	of~\eqref{eq:minmax_pb} and the CP algorithm beyond the convex--concave setting.

	\subsection{Nonconvex Chambolle--Pock methods}\label{sec:related_work}
	When $g$ is nonconvex, a saddle point of~\eqref{eq:minmax_pb} may not exist or be intractable~\cite{daskalakis2021complexity}. The analysis instead focuses on finding  critical points of $\Phi$ or $\la$.
    Analysis has been carried out for the special case where nonconvexity comes from $g$ being the composition of a convex function and a nonlinear operator, see~\cite{valkonen2014primal,clason2017primal,Clason2019}.

	For a general nonconvex function $g$, the convergence of bounded sequences of iterates to critical points of $\Phi$ has been shown under the Kurdyka--\L{}ojasiewicz (KL) property, for $\alpha=1$ and either $\theta=0$~\cite{sun2018precompact} or $\theta=1$ with extrapolation on the primal variable $x$~\cite{shumaylov2024weakly}. Bednarczuk et al.~\cite{bednarczuk2026primal}  extrapolate exactly one of the two variables (primal or dual)  with $\theta\in[0,1]$ and obtain convergence to saddle points, but only locally (close enough to the set of saddle points) and assuming that $\la$ verifies a growth condition called ``inf-sharpness condition''.
	When $f(A\cdot)$ is strongly convex enough to make $\Phi$ convex, the primal iterates converge to the unique minimizer for $\theta\in[0,1]$~\cite{mollenhoff2015primal}. When $\Phi$ remains nonconvex, alternating proximal methods, where $\langle Ax,y\rangle$ is replaced by a general coupling function~\cite{BohmAlternating2023,Cohen2025AlternatingandParallelProximalGradientMethods,tapia2026convergence}, cover more problems at the price of more restrictive step-sizes, and use neither extrapolation nor relaxation ($\theta=0$ and $\alpha=1$).
	To the best of our knowledge, no analysis covers $\theta>1$ or $\alpha<1$ in the weakly convex-strongly concave setting.
	This creates further restrictions on admissible step-sizes than for convex CP methods~\cite{banert2026chambollepock,upadhyaya2026chambollepock,WuMa2026} as the choice of $\theta$ and $\alpha$ determines the admissible step-sizes, which has consequences for Plug-and-Play image restoration (see Section~\ref{sec:pnp}).

	\subsection{Contributions}\label{sec:contributions}
    We provide new convergence results for Algorithm~\ref{alg:cp} in the weakly convex-strongly concave setting, to optimize nonconvex problems~\eqref{eq:min_pb}. Our contributions are as follows:
	\begin{itemize}
		\item For $\alpha=1$ and any $\theta\geq 0$, we prove that bounded sequences of iterates $x^k$ have finite length and converge globally to a critical point of $\Phi$ when $\Phi$ is semi-algebraic (Theorem~\ref{thm:main}, Section~\ref{sec:convergence}).
		The proof relies on the abstract framework of~\cite{Cohen2025AlternatingandParallelProximalGradientMethods} and a Lyapunov sequence we propose.
		To the best of our knowledge, this is the first convergence result for $\theta>1$ in this setting.
		\item For $0<\alpha<1$, we show that every cluster point of the iterates is a critical point of $\Phi$, without the KL property (Proposition~\ref{prop:alpha_small}).
		\item We show how these results allow for larger step-sizes compared to prior work (Section~\ref{sec:stepsize_rules}):
		Our step-sizes are less restrictive than those of~\cite{shumaylov2024weakly}, and for $\theta=1$ the condition on $\tau\sigma$ is less restrictive than that of~\cite{bednarczuk2026primal} (see Table~\ref{tab:stepsizes}).
		\item For Plug-and-Play imaging, where $\tau=1$ is imposed (see Section~\ref{sec:pnp}), our results allow \emph{arbitrarily large regularization parameters} by taking small values of $\alpha\to 0$. This brings a solution to a known issue of Plug-and-Play that was limited in its regularization parameter~\cite{hurault2024convergent}. We evidence this in numerical experiments on deblurring and super-resolution (Section~\ref{sec:experiments}).
	\end{itemize}

	\section{Preliminary elements for the convergence analysis}

	We briefly provide the necessary background and auxiliary results on variational
	analysis for nonconvex functions required to analyze Algorithm~\ref{alg:cp}.

	\paragraph{\textbf{Notations}} We denote by $\norm{\cdot}$ the $\ell^2$-norm endowed with the canonical inner product $\langle\cdot,\cdot\rangle$, $\dom$ denotes the effective domain of a function, $\crit h := \{x : 0 \in \partial h(x)\}$ is the set of critical points of a function $h$, where $\partial$ is the limiting subdifferential (Definition~\ref{def:subdiff} in Appendix~\ref{app:background}), $\N$ is the set of positive integers and $\No := \N \cup \{0\}$, $\norm{A}$ is the spectral norm of the operator $A$, and $\id$ is the identity operator.

	\begin{definition}[Strong/weak convexity]\label{def:convexity}
		Let $h: \R^d \to \bar{\R}$ and $M>0$, then $h$ is $M$-strongly convex if $h(x) - M/2\norm{x}^2$ is convex and $M$-weakly convex if $h(x) + M/2\norm{x}^2$ is convex.
	\end{definition}

	We say that a function $h$ is strongly concave if $-h$ is strongly convex.

	To close this section, we state a result that estimates the one-step variation of $g$ and of $f^{*}$, which we recall are $\rho$-weakly convex and $\mu$-strongly convex, respectively, as well as the difference between consecutive dual iterates generated by~\eqref{eq:cp_dual}. Since $g$ is weakly convex, the proximal step~\eqref{eq:cp_primal} may be empty or set-valued. To ensure that it is well defined, we make the following assumption.

	\begin{assumption}\label{ass:single_valued_prox}
		We assume $\tau\rho<1$, so that the proximal step~\eqref{eq:cp_primal} is single-valued.
	\end{assumption}

	\begin{lemma}[One-step estimates]
		\label{lem:one_step}
		Let Assumption~\ref{ass:single_valued_prox} hold and consider Algorithm~\ref{alg:cp} with $\sigma>0$, $\alpha\in(0,1]$ and $\theta\geq 0$. Then its iterates $(x^{k},y^{k})_{k \in \N}$ satisfy:
		\begin{enumerate}[label=(\roman*)]
			\item $g(x^{k+1}) - g(x^k) \leq - \langle A\left(x^{k+1}-x^k\right), y^{k+1}_{\theta} \rangle - \left( \frac{1-\rho\tau}{\alpha\tau} + \frac{\rho}{2} \right)\norm{x^{k+1}-x^k}^2$, for $k \in \No$. \label{lem:one_step_i}

			\item $f^*(y^{k+1}) - f^*(y^{k}) \geq \langle Ax^{k-1} -\frac{1}{\sigma}(y^k - y^{k-1}), y^{k+1} - y^k \rangle + \frac{\mu}{2}\norm{y^{k+1}-y^k}^2$, for $k \in \N$.\label{lem:one_step_ii}

			\item $\langle y^k-y^{k-1} + \sigma A(x^k -x^{k-1}), y^{k+1} -y^k \rangle \geq (1 + \mu\sigma) \norm{y^{k+1}-y^k}^2$, for $k \in \N$. \label{lem:one_step_iii}
		\end{enumerate}
	\end{lemma}

	The proof is provided in Appendix~\ref{app:proof_one_step}. It relies on the weak convexity of $g$, through the three-point inequality (Proposition~\ref{prop:three_point}), and on the strong convexity of $f^{*}$, combined with the first-order optimality conditions of the dual step~\eqref{eq:cp_dual}
	in the Algorithm~\ref{alg:cp}.

	\begin{remark}
		For convex functions, the relaxation parameter $\alpha$ is typically chosen in $(0,2)$ (see, \emph{e.g.},~\cite{pesquet2026nonlinear}), but since $g$ is weakly convex, however, the proof of Lemma~\ref{lem:one_step}-item~\ref{lem:one_step_i} requires the more restrictive choice $\alpha \in (0,1]$.
	\end{remark}

	\section{Convergence analysis}\label{sec:convergence}
	Before stating our main result (Theorem~\ref{thm:main}), we first introduce the Lyapunov sequence and the assumptions the analysis relies on.
	We consider the Lyapunov sequence $\e^k := \Phi(x^k) + \frac{1}{2}\nu_k^2$, for $k\in \N$, where
	\begin{align}
		\nu_k^2 &:=\frac{\cte}{\sigma}\norm{y^k-y^{k-1}+\sigma A(x^k-x^{k-1})}^2 -2\g_f(x^k,y^k), \label{eq:nu}
	\end{align}
	$\omega>0$ is a parameter and $\g_f(x^k,y^k) := f(Ax^k) + f^*(y^k) - \langle Ax^k,y^k \rangle$ denotes the Fenchel-Young gap of the dualized term $f \circ A$ introduced in~\eqref{eq:min_pb}.
	We make the following assumption on $\Phi$.
	\begin{assumption}\label{ass:semialgebraic}
		The function $\Phi$ is semi-algebraic.
	\end{assumption}
	Semi-algebraic functions are those whose graph is a finite union of sets defined by finitely many polynomial equalities and inequalities. This is a broad class, stable under sums and compositions (see~\cite{bolte2014proximal} for a full definition).
	They satisfy the KL property, which is what the proof of Theorem~\ref{thm:kl} relies on. This type of assumption is common in the analysis of nonconvex primal-dual methods~\cite{sun2018precompact,shumaylov2024weakly}. We now state our main assumption on the iterates of our algorithm.

	\begin{assumption}\label{ass:bounded}
		The sequence $(x^k)_{k \in \N}$ produced by Algorithm~\ref{alg:cp} is bounded.
	\end{assumption}
	Assumption~\ref{ass:bounded} holds in several practical cases. Notably, we show hereafter that $\forall k\in\N, \Phi(x^k)\leq\e^1$, (see \eqref{cond:descent}) therefore a sufficient condition for Assumption~\ref{ass:bounded} to hold is that $\Phi$ is coercive.
	Indeed, in that case, a subsequence with $\norm{x^{k_j}}\to+\infty$ would imply $\Phi(x^{k_j})\to+\infty$, which would contradict $\Phi(x^{k_j})\leq\e^1$, so $(x^k)_{k\in\N}$ is bounded.

	\begin{theorem}\label{thm:main}
		Let Assumptions~\ref{ass:single_valued_prox},~\ref{ass:semialgebraic} and~\ref{ass:bounded} hold true. Consider  $(x^k,y^k)_{k \in \N}$ the sequence given by Algorithm~\ref{alg:cp} for\footnote{This means $ x^{k+1}=\bx^k$ in~\eqref{eq:cp_relax}.} $\alpha=1$. Then for all $\cte > 0$ such that $\tau>0, \sigma>0, \theta\geq 0$ satisfy:
		\begin{equation}\label{eq:stepsize_condition}
			\cte \mu\sigma > 1 \quad \text{and} \quad  \alpha\tau\sigma \norm{A}^2 \left( \cte + \frac{(\cte - \theta)^2}{(2 + \mu\sigma)(\cte \mu\sigma-1)} \right) < 2 - (2-\alpha)\tau\rho,
		\end{equation}
		we have that $\sum_{k=1}^{+\infty} \norm{x^k - x^{k-1}} <+\infty$ (finite length) and $x^k \xrightarrow[k \to +\infty]{} x^* \in \crit\Phi$.
	\end{theorem}

	Theorem~\ref{thm:main} holds for any extrapolation parameter $\theta\geq 0$. To the best of our knowledge, existing analyses of the CP method in nonconvex settings are restricted to $\theta\in[0,1]$ and focus mostly on primal extrapolation~\cite{sun2018precompact,Clason2019,shumaylov2024weakly,bednarczuk2026primal} (see~\cite[Rem.~3]{bednarczuk2026primal} for dual extrapolation).
	Note that the constant $\cte$ does not enter Algorithm~\ref{alg:cp}, it is a free parameter coming from the Lyapunov analysis. While the result holds for any $\cte$ satisfying \eqref{eq:stepsize_condition}, we will later take specific choices of $\cte$ to set the step-sizes.
	Explicit conditions on $\tau$, $\sigma$, $\theta$ and $\alpha$ ensuring \eqref{eq:stepsize_condition} are presented in Section~\ref{sec:stepsizes}.
	We stress that Theorem~\ref{thm:main} works exclusively for $\alpha=1$. For $0<\alpha<1$ we later obtain a weaker result in Section~\ref{sec:alpha_small}.

	\subsection{Abstract convergence framework}

	To prove Theorem~\ref{thm:main}, we rely on the abstract convergence result developed by Cohen and Teboulle~\cite{Cohen2025AlternatingandParallelProximalGradientMethods}, which we state below.

	\begin{definition}[\cite{Cohen2025AlternatingandParallelProximalGradientMethods}]\label{def:descent_sequence}
		Let $\Phi: \R^d \to \bR$ be a proper and l.s.c.\ function. We say that the pair $(x^k,\nu_k)_{k \in \N}$, with $(x^k,\nu_k) \in \operatorname{dom}(\Phi) \times \R_{\geq 0}$
		for every $k \in \N$, is a \emph{perturbed gradient-like descent sequence} w.r.t.\
		$\Phi$ if the following conditions hold:
		\begin{enumerate}[label=(\textbf{C\arabic*}), ref=C\arabic*, leftmargin=*, align=left]
			\item \label{cond:descent} (\emph{Perturbed sufficient decreasing}). There exists $\eta_1 >0 $ such that:
			\begin{equation*}
				\eta_1 \left(\norm{x^{k+1}-x^k}^2 + \nu_k^2 \right) \leq \left( \Phi(x^k) + \frac12 \ \nu_k^2 \right) - \left( \Phi(x^{k+1}) + \frac12 \ \nu_{k+1}^2 \right) \quad \forall k \in \N.
			\end{equation*}

			\item \label{cond:relative_error} (\emph{Relative error}) There exists $\eta_2 > 0$ such that $\forall k \in \N$, $\exists \xi^{k+1} \in \partial \Phi(x^{k+1})$ that fulfills $\norm{\xi^{k+1}} \leq \eta_2 \left( \norm{x^{k+1}-x^k} + \nu_k \right)$.

			\item \label{cond:continuity}  (\emph{Continuity condition})
			For any sub-sequence $(x^{k_j})_{j \in \N}$ converging to some $x^\infty$, $\limsup_{j \to +\infty} \Phi(x^{k_j}) \leq \Phi(x^\infty)$.

		\end{enumerate}
	\end{definition}

	\begin{remark}
		As pointed out in~\cite[Def.~2]{Cohen2025AlternatingandParallelProximalGradientMethods},
		when $\nu_k \equiv 0$, Definition~\ref{def:descent_sequence} reduces to
		the well-known gradient-like descent framework introduced by Bolte et al., \cite{bolte2014proximal}.
	\end{remark}

	Under additional assumptions on $\Phi$ and on $(x^k)_{k\in\N}$, these three conditions yield the following global convergence result.

	\begin{theorem}[\cite{Cohen2025AlternatingandParallelProximalGradientMethods}]\label{thm:kl}
		Let $(x^k,\nu_k)_{k \in \N}$ be a \emph{perturbed gradient-like descent sequence} w.r.t.\ a proper, l.s.c.\ and semi-algebraic function $\Phi$, with $(x^k)_{k \in \N}$ bounded.
		Then, $(x^k)_{k \in \N}$ has finite length, $\nu_k \to 0$, and $x^k \to x^* \in \crit \Phi$ as $k \to +\infty$.
	\end{theorem}

	Now that the strategy is outlined, the rest of the proof resorts to showing that $(x^k,\nu_k)_{k\in\N}$ is \emph{indeed} a \emph{perturbed gradient-like descent sequence} for $\Phi$, where $(x^k)_{k\in\N}$ is generated by~\eqref{eq:cp_relax} and the perturbation $(\nu_k)_{k\in\N}$ is defined in~\eqref{eq:nu}.

	\subsection{Proof of Theorem~\ref{thm:main}}\label{sec:proof_main}

	We begin by showing that the perturbation $\nu_k$ in~\eqref{eq:nu} is well defined, namely that $\nu_k \geq 0$, for all $ k \in \N$ and derive some useful relations between its two components $\norm{y^k-y^{k-1}+\sigma A(x^k-x^{k-1})}^2$ and $\g_f(x^k,y^k)$.

	\begin{lemma} [Proof in Appendix~\ref{app:proof_nu}]\label{lem:nu}
		Let $\cte >0$ such that $\cte\mu\sigma > 1$. Then the iterates $(x^{k},y^{k})_{k \in \N}$ generated by Algorithm~\ref{alg:cp} and the perturbation sequence $(\nu_k)_{k \in \N}$ defined in~\eqref{eq:nu} satisfy:
		\begin{enumerate}[label=(\roman*)]
			\item $\displaystyle 0 \leq \g_f(x^k,y^k) \leq \frac1{2\mu\sigma^2} \norm{y^k-y^{k-1} +\sigma A(x^k-x^{k-1})}^2$.\label{lem:nu_i}

			\item $\displaystyle \frac{\cte \mu \sigma-1}{\mu\sigma^2} \norm{y^k-y^{k-1} +\sigma A(x^k-x^{k-1})}^2 \leq \nu^2_k \leq \frac{\cte}{\sigma} \norm{y^k-y^{k-1} +\sigma A(x^k-x^{k-1})}^2$.\label{lem:nu_ii}

			\item $\displaystyle \norm{y^{k+1}-y^k} \leq \frac{\sigma \sqrt{\mu}}{ (1+\mu\sigma)\sqrt{\cte\mu\sigma -1 } } \nu_k$.\label{lem:nu_iii}
		\end{enumerate}
	\end{lemma}
	Next, we show that the proposed pair $(x^k,\nu_k)_{k \in \N}$ satisfies the conditions~\eqref{cond:descent},~\eqref{cond:relative_error},~\eqref{cond:continuity}.

	\begin{proposition}\label{prop:conditions}
		Let Assumption~\ref{ass:single_valued_prox} hold true. Let $(x^{k},y^{k})_{k \in \N}$ be the sequence defined by Algorithm~\ref{alg:cp} with $0< \alpha\leq 1$ and $\theta\geq 0$.
		Let $\omega>0$ be such that~\eqref{eq:stepsize_condition} is satisfied and $(\nu_k)_{k \in \N}$ as defined in~\eqref{eq:nu}. Then

		\begin{enumerate}[label=(\roman*)]
			\item\label{prop:conditions_i} \eqref{cond:descent} holds true.

			\item\label{prop:conditions_ii} There exists $\eta_2^{\alpha} > 0$ such that, for all $k \in \N$, there is $\bxi^{k} \in \partial \Phi(\bx^{k})$ satisfying $\norm{\bxi^{k}} \leq \eta_2^{\alpha} \left( \norm{x^{k+1}-x^k} + \nu_k \right)$.

			\item\label{prop:conditions_iii}  Assume, in addition, that Assumption~\ref{ass:bounded} holds. Then $\nu_k\to 0$, $\norm{x^{k+1}-x^k}\to 0$, $\norm{y^{k+1}-y^k}\to 0$ and $\Phi(x^k)\to l\in\R$ as $k\to+\infty$ and \eqref{cond:continuity} holds.
		\end{enumerate}

		In particular,  when $\alpha=1$, we have $\bx^k = x^{k+1}$ so setting $\xi^{k+1}:=\bar{\xi}^k$ and $\eta_2:=\eta_2^1$, item~\ref{prop:conditions_ii} is precisely condition~\eqref{cond:relative_error}.
		Therefore, under Assumption~\ref{ass:bounded} and $\alpha=1$, $(x^k,\nu_k)_{k\in\mathbb{N}}$ is a perturbed gradient-like descent sequence w.r.t. $\Phi$.
	\end{proposition}

	The full proof is detailed in Appendix~\ref{app:proof_conditions}. In a nutshell, item \ref{prop:conditions_i} is shown using Lemmas~\ref{lem:one_step} and~\ref{lem:nu}, while the proof of item~\ref{prop:conditions_ii} relies on the first-order
	optimality conditions of the proximal steps~\eqref{eq:cp_dual} and~\eqref{eq:cp_primal}, and the identity $\partial\Phi(\bx^{k}) = \partial g(\bx^{k}) + A^{T}\nabla f(A\bx^{k})$ thanks to the fact that $f$ is $C^1$, see~\cite[Ex.~8.8, p.~304]{rockafellar1998variational}. Finally, we use item \ref{prop:conditions_i} and the $1/\mu$-Lipschitz continuity of $\nabla f$ to prove item~\ref{prop:conditions_iii}.

	Theorem~\ref{thm:main} then follows directly: for $\alpha=1$, Proposition~\ref{prop:conditions} shows that $(x^k,\nu_k)_{k\in\N}$ is a perturbed gradient-like descent sequence, and Assumptions~\ref{ass:semialgebraic} and~\ref{ass:bounded} allow us to apply Theorem~\ref{thm:kl}.
	Theorem~\ref{thm:main} is not stated for $\alpha \in (0,1)$ because we only managed to prove that $(x^k,\nu_k)_{k \in \N}$ is a perturbed gradient-like descent sequence for $\alpha=1$ (see Proposition~\ref{prop:conditions}).
	In the next subsection, we provide weaker results for $0<\alpha<1$.

	\subsection{Case $0<\alpha <1$}\label{sec:alpha_small}

	We cannot directly extend Theorem~\ref{thm:main} to $\alpha\in(0,1)$ because \emph{to the best of our knowledge}, no available variant of the
	abstract convergence framework (Definition~\ref{def:descent_sequence})
	can be applied in that case.
	We point out that Hurault et al.~\cite{hurault2024convergent} seem to have encountered similar difficulties in establishing a result analogous to ours for a different method. For Algorithm~\ref{alg:cp} we still establish a convergence result, albeit weaker.

	\begin{proposition}[Proof in Appendix~\ref{app:proof_alpha_small}]\label{prop:alpha_small}
		Let Assumption~\ref{ass:single_valued_prox} hold true and $\theta \geq 0$, $0<\alpha\leq 1$, and let $\cte >0$ satisfy~\eqref{eq:stepsize_condition} . Then every cluster point of the sequence $(x^k)_{k \in \N}$ generated by Algorithm~\ref{alg:cp} is a critical point of~ $\Phi$.
	\end{proposition}

	\section{Toward enlarged step-sizes}\label{sec:stepsizes}

	The convergence results of Section~\ref{sec:convergence} require the step-sizes $\tau$ and $\sigma$, the parameters $\theta\geq 0$ and $\alpha$, and the parameter $\cte$ of~\eqref{eq:nu} to satisfy~\eqref{eq:stepsize_condition}. We derive the largest step-sizes allowed by this condition and compare them with the literature (Section~\ref{sec:stepsize_rules}), then show an important positive consequence for Plug-and-Play imaging (Section~\ref{sec:pnp}).

		\subsection{Step-size rules}\label{sec:stepsize_rules}
	Theorem~\ref{thm:main} holds for any $\cte>1/(\mu\sigma)$ satisfying~\eqref{eq:stepsize_condition}. Choosing the value of $\cte$ that minimizes the left-hand side of~\eqref{eq:stepsize_condition} gives the largest step-sizes (see Appendix~\ref{app:omega} for the computation). We state the resulting rule for $0<\alpha\leq 1$, although the convergence result is stronger for $\alpha=1$:
	\begin{equation}\label{eq:stepsize_rule}
		\alpha\tau\norm{A}^2 \max\left( \frac{2+\mu\sigma-2\theta\mu\sigma}{\mu^2\sigma}, \frac{\sigma(1+2\theta)}{2+\mu\sigma} \right) < 2-(2-\alpha)\tau\rho.
	\end{equation}
	The maximum is the first term if $\theta\mu\sigma\leq 1$ and the second one if $\theta\mu\sigma\geq 1$. Also, the maximum is at least $1/\mu$, with equality when $\theta\mu\sigma=1$. So for a given $\sigma$ choosing $\theta=1/(\mu\sigma)$ allows the largest $\tau$, given by $\alpha\tau\norm{A}^2/\mu<2-(2-\alpha)\tau\rho$. Table~\ref{tab:stepsizes} compares this rule, for $\alpha=1$ and $\theta\mu\sigma\geq 1$, with those of~\cite{shumaylov2024weakly,bednarczuk2026primal}.
	\begin{table}[t]
		\centering
		\caption{Sufficient step-size conditions under $\tau\rho < 1$, with $\alpha=1$ in Algorithm~\ref{alg:cp} (\emph{i.e.,} $\bar{x}^k=x^{k+1}$). Our conditions are~\eqref{eq:stepsize_rule} with $\theta\mu\sigma > 1$.}
		\label{tab:stepsizes}
		\setlength{\tabcolsep}{2.9pt}
		\renewcommand{\arraystretch}{0.5}
		\begin{tabular}{lccc}
			\hline\noalign{\smallskip}
			& \cite{shumaylov2024weakly} (~$\theta=1$) & \cite{bednarczuk2026primal} (~$\theta \in [0,1]$) & Ours (~$\theta \in (0,+\infty)$) \\
			\noalign{\smallskip}\hline\noalign{\smallskip}
			$\sigma >$       & $3/\mu$ & $0$ & $1/(\theta\mu)$ \vspace{0.1cm}\\
			$\tau\sigma <$   & $1/\norm{A}^2$ & $\min\{1,(1-\tau\rho)^2/\theta^2\}/\norm{A}^2$ & $(2-\tau\rho)(2+\mu\sigma)/\bigl((1+2\theta)\norm{A}^2\bigr)$ \vspace{0.2cm}\\
			extrapolation & primal & dual & dual \\
			\noalign{\smallskip}\hline
		\end{tabular}
	\end{table}

	For $\theta=1$, which is the setting of~\cite{shumaylov2024weakly}, our conditions read $\sigma>1/\mu$ and $\tau\sigma<(2-\tau\rho)(2+\mu\sigma)/(3\norm{A}^2)$. Both are less restrictive than $\sigma>3/\mu$ and $\tau\sigma<1/\norm{A}^2$ from~\cite{shumaylov2024weakly}, since $(2-\tau\rho)(2+\mu\sigma)/3>1$ whenever $\tau\rho<1$ and $\mu\sigma> 1$.
	Compared with~\cite{bednarczuk2026primal}, our condition on $\tau\sigma$ is weaker for $\theta=1$, but the one on $\sigma$ is not. However, their analysis relies on an ``inf-sharpness'' condition~\cite[Def.~5]{bednarczuk2026primal} which can fail for weakly convex-strongly concave problems as simple as
    \begin{equation}\label{eq:toy_problem}
			\min_{x \in \R} \max_{y \in \R} \ \la(x,y) := x^2(x-1)^2 + xy - y^2.
    \end{equation}
	The above fits~\eqref{eq:minmax_pb} with $g(x)=x^2(x-1)^2$, $A= \id$ and $f^*(y)=y^2$
		(so $\rho=1$ and $\mu=2$), but does  not satisfy the inf-sharpness
		condition (see
		Appendix~\ref{app:inf_sharpness}).
    Their result is also local, as it requires the initialization to be close enough to the set of saddle points~\cite{bednarczuk2026primal}.

	\subsection{A larger regularization parameter for Plug-and-Play}\label{sec:pnp}

	We now use our results in the Plug-and-Play (PnP) setting, for a specific imaging application
	$\min_{x \in \R^d} \ g(x) + \lambda f(x)$, where $g$ is a weakly convex	regularizer, $f$ is a data-fidelity term, and $\lambda>0$ balances the tradeoff between the two.
	Here, we consider $f(x) = \frac{1}{2} \norm{Ax-b}^2$, where $b\in\R^n$ is a degraded observation of a clean image through a linear operator $A:\R^d\to\R^n$. By dualization on the data-fidelity, we can write the problem as a min-max one of the form~\eqref{eq:minmax_pb}:
	\begin{equation}\label{eq:pnp}
		\min_{x \in \R^d} \max_{y \in \R^n} \ g(x) + \langle Ax-b, y \rangle
		- \frac{1}{2\lambda}\norm{y}^2.
	\end{equation}
	We can then use Algorithm~\ref{alg:cp}, with $f^*(y) = \langle b, y \rangle + \frac{1}{2\lambda}\norm{y}^2$, the conjugate of $z \mapsto \frac{\lambda}{2}\norm{z-b}^2$.
	The specificity of PnP is that $g$ is a function whose proximal operator (used in the primal step~\eqref{eq:cp_primal}) is implemented as a learned denoiser (a neural network) $D_{\beta}$, whose hyper-parameter $\beta>0$, called the noise level, sets the strength of the denoising\footnote{Formally we should write $g^\beta$ as it depends on the denoising parameter.}:
	$\prox{g}(\cdot)\approx D_{\beta}(\cdot)$. This denoiser~\cite{hurault2022proximal} is trained once and for all and plays the role of $\prox{\tau g}$, for a weakly convex $g$ with $\rho < 1$. It is trained only for the value $\tau=1$, so the primal step-size $\tau$ \emph{cannot be tuned to meet the requirements of Theorem~\ref{thm:main}}.
	Identifying~\eqref{eq:pnp} with~\eqref{eq:minmax_pb}, the modulus of strong convexity is $\mu=1/\lambda$, so~\eqref{eq:stepsize_rule} is a condition on $\lambda$. We take $\theta\mu\sigma=1$, which minimizes the left-hand side of~\eqref{eq:stepsize_rule} (Section~\ref{sec:stepsize_rules}), so that~\eqref{eq:stepsize_rule} reads $\alpha\tau\norm{A}^2/\mu<2-(2-\alpha)\tau\rho$. With $\tau=1$ and $\mu=1/\lambda$, this gives the largest admissible~$\lambda$:
	\begin{equation}\label{eq:pnp_lambda}
		\lambda < \frac{2-(2-\alpha)\rho}{\alpha\norm{A}^2}.
	\end{equation}

	The fact that learned proximal denoisers acting as proximal operators allow only $\tau=1$  restricts the regularization parameter $\lambda$. This is a common problem in the PnP literature. For example, \cite{hurault2024convergent} proposes a proximal algorithm where the constraint is $\lambda < 1/(\rho\norm{A}^2)$, which to \emph{the best of our knowledge was the largest available bound} on $\lambda$ for a PnP algorithm with $\tau=1$, without requiring Lipschitz $\nabla g$.

    Our work improves this bound, indeed, if we consider $0<\alpha<1$, then $\lambda$ can be taken arbitrarily large in \eqref{eq:pnp_lambda}.
	In particular, since $\rho<1$, the simple choice
	$\alpha = \rho$ gives
	$\lambda < \left(1+(1-\rho)^2\right)/(\rho\norm{A}^2)$, which already improves the bound $1/(\rho\norm{A}^2)$ of Hurault et al.~\cite{hurault2024convergent}.
	This gain comes at the cost of weaker theoretical guarantees when $\alpha<1$ (Proposition~\ref{prop:alpha_small}) and of slowing down the algorithm since by~\eqref{eq:cp_relax} each iteration uses a fraction $\alpha$ of the proximal point $\bx^k$. Yet, it allows tuning $\lambda$ over a significantly larger range than what is usually doable for proximal PnP.

	\section{Numerical experiments}\label{sec:experiments}

	In this section, we consider three nonconvex-strongly concave problems to evaluate the performance of the Algorithm~\ref{alg:cp}.

\begin{figure}[t]
		\centering
		\begin{minipage}{0.35\textwidth}
			\includegraphics[width=\linewidth]{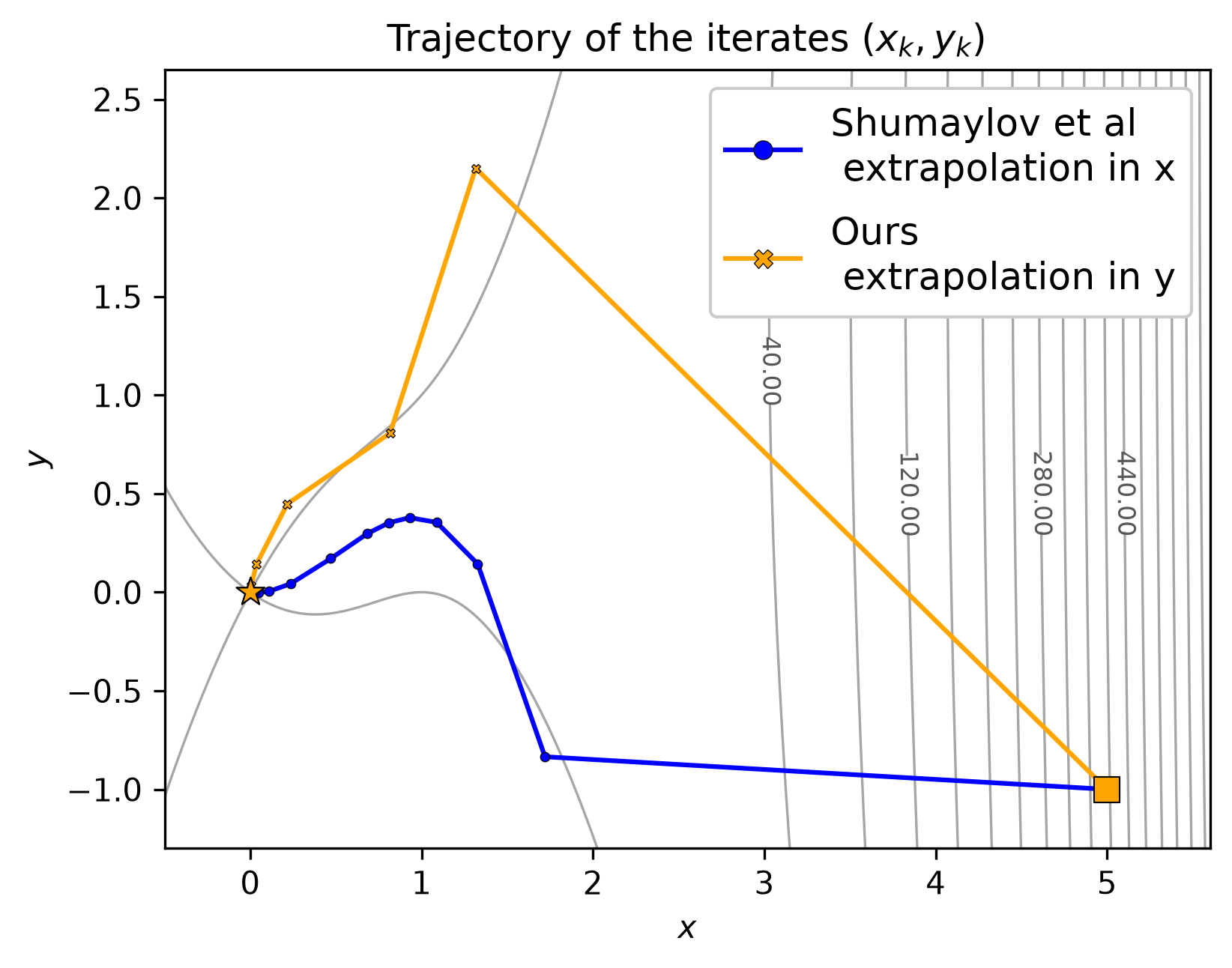}
		\end{minipage}
		\hspace{0.1cm}
		\begin{minipage}{0.35\textwidth}
			\includegraphics[width=\linewidth]{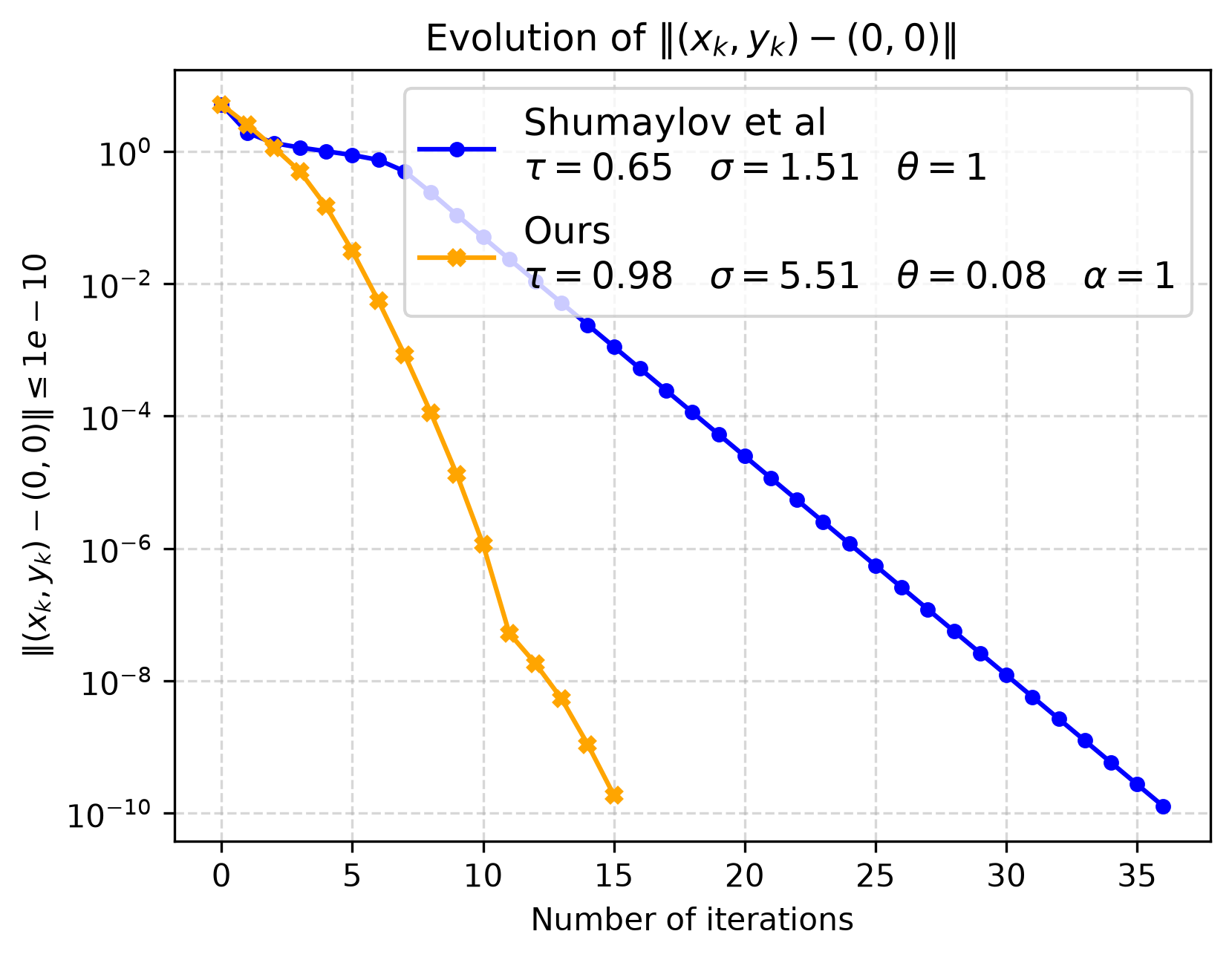}
		\end{minipage}
		\caption{Step-size effect comparison on \eqref{eq:toy_problem}, starting from the initial point $(x_0,y_0)=(5,-1)$. \emph{Left:} Trajectories of the iterates $(x^k,y^k)_{k \in \No}$.
		\textit{Right:} distance of the iterates to the saddle point.}
		\label{fig:toy}
	\end{figure}

	\textbf{Toy experiment.} We compare Algorithm~\ref{alg:cp} with $\alpha=1$ and the algorithm of \cite{shumaylov2024weakly} on \eqref{eq:toy_problem}, whose unique saddle point is $(0,0)$. We use the largest step-size allowed for each method (\eqref{eq:stepsize_rule} for Algorithm~\ref{alg:cp} and Table~\ref{tab:stepsizes} for~\cite{shumaylov2024weakly}), and the hyper-parameters are reported in Fig.~\ref{fig:toy}.
	Beyond the step-sizes, the two CP methods differ in the variable on which the extrapolation step is performed:  primal $x$ for \cite{shumaylov2024weakly}, dual $y$ for Algorithm~\ref{alg:cp}.
	Our approach, which uses larger step-sizes, converges to the saddle point much faster.

	We now focus on PnP image experiments where we recall that the proximal operator of $g$ in the primal step~\eqref{eq:cp_primal} is replaced by a learned denoiser $D_{\beta}$ (see Section~\ref{sec:pnp}).
	The denoiser of~\cite{hurault2022proximal} is the proximal operator of a $\rho$-weakly convex function with $\rho<1/2$~\cite[Prop.~5]{hurault2024convergent}, under a Lipschitz condition on the network that its training only enforces near natural images, so we set $\rho=1/2$ and Assumption~\ref{ass:single_valued_prox} holds with $\tau=1$.
	We consider two tasks, deblurring and super-resolution.
	In both the observation is $b = Ax^{*} + \bruit$, where $x^{*}$ is the clean image and $\bruit\in\R^n$ is additive Gaussian noise with standard deviation $\delta\geq 0$.

    \noindent
	\textbf{Deblurring.} The operator $A$ is a convolution with a blur kernel under circular boundary conditions. Hence $A = F\Lambda F^*$, where $F$ is the unitary matrix of the discrete Fourier transform ($F^*$ being its inverse) and $\Lambda$ is a diagonal matrix.

    \noindent
	\textbf{Super-resolution.} The observation $b$ is a low-resolution image obtained from a high-resolution image $x^* \in \R^d$, with $A = SH$, where $H \in \R^{d \times d}$ is a convolution with a blur kernel and $S \in \R^{n \times d}$ is the standard $s$-fold down-sampling operator, so that $d = s^2 n$.

\begin{figure}[t]
		\centering
		\includegraphics[width=\linewidth]{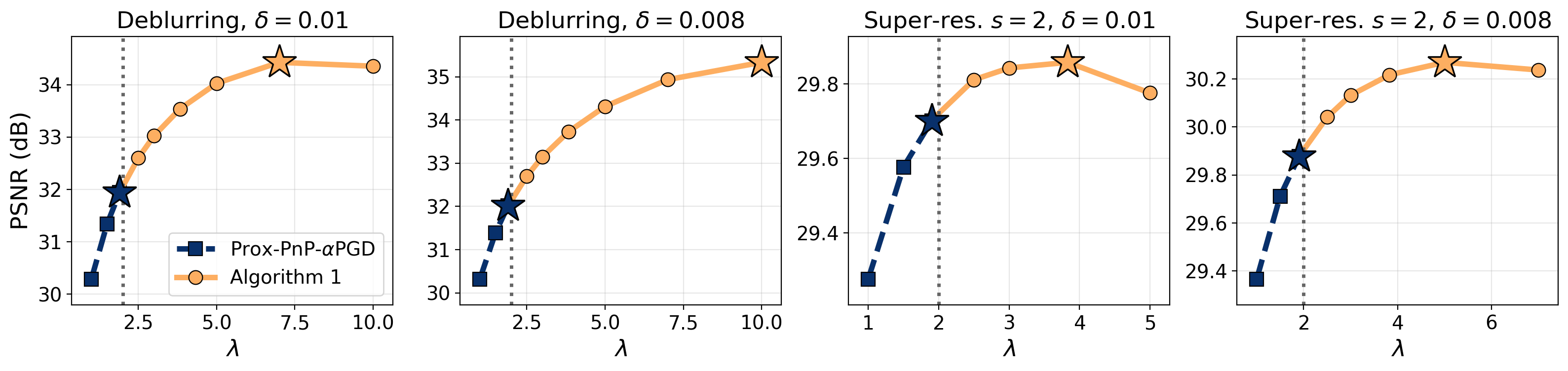}
		\caption{PSNR (dB) on the Set3C dataset as a function of $\lambda$, averaged over the blur kernels. The dotted line is the bound $\lambda<2$ of Prox-PnP-$\alpha$PGD~\cite{hurault2024convergent}. For Algorithm~\ref{alg:cp}, $\alpha$ is the largest value allowed by~\eqref{eq:pnp_lambda}. Stars mark the best $\lambda$ of each method.}
		\label{fig:pnp_lambda}
	\end{figure}

	We compare our method with Prox-PnP-$\alpha$PGD~\cite{hurault2024convergent}
	at small noise standard deviations $\delta\in\{0.008, 0.01\}$, which is the regime where little regularization, \emph{i.e.} large values of $\lambda$ in \eqref{eq:pnp}, is of interest.
  Since $\alpha<1$ in our experiments, Proposition~\ref{prop:alpha_small} applies: every cluster point of the iterates is a critical point of $\Phi$.
	The convergence of Prox-PnP-$\alpha$PGD is proved in~\cite[Cor.~2]{hurault2024convergent}.
	Figure~\ref{fig:pnp_lambda} reports the	results on several deblurring and super-resolution instances.

	To evaluate the performance of the proposed method, we use the Set3C dataset, center-cropped to $256\times256$ pixels. Our implementation relies on the open-source
	Python library \texttt{DeepInverse}~\cite{tachella2025deepinverse}. In particular,
	the observations $b$ are generated with the \texttt{Downsampling} operator for
	super-resolution and the \texttt{BlurFFT} operator for deblurring, and the denoiser
	$D_\beta$ is the \texttt{ProxDRUNet} denoiser~\cite{hurault2022proximal} where the noise level of the denoiser is $\beta = 0.02$ for both methods.

\begin{figure}[t]
		\centering
		\setlength{\tabcolsep}{1pt}
		\begin{tabular}{@{}cccccccc@{}}
			\rotatebox[origin=c]{90}{\tiny $(\Phi(\bx^k)-\Phi^*)/(\Phi(\bx^0)-\Phi^*)$} & \raisebox{-0.5\height}{\includegraphics[width=0.229\linewidth]{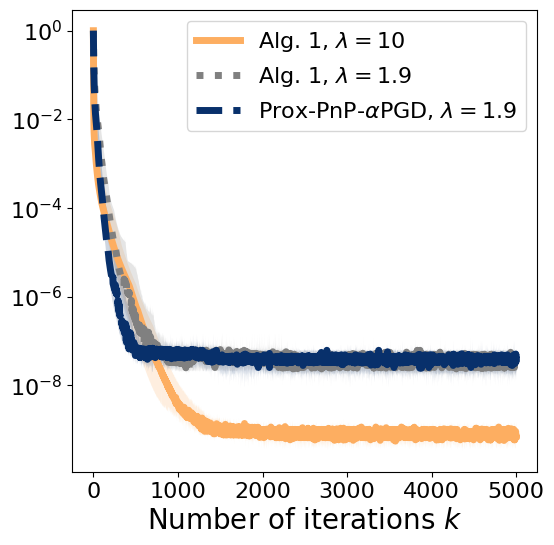}} &
			& \raisebox{-0.5\height}{\includegraphics[width=0.229\linewidth]{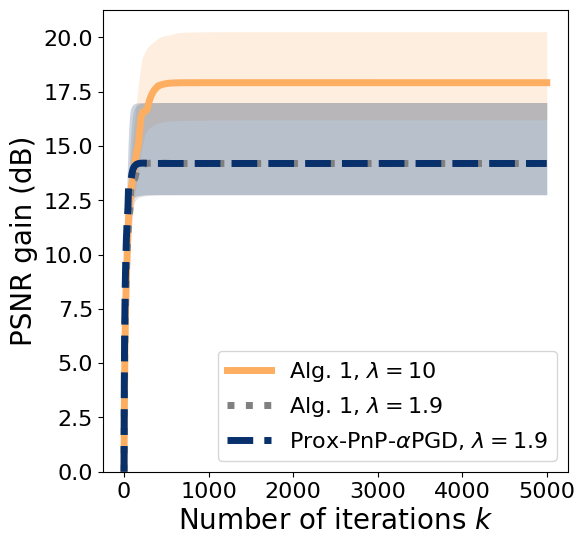}} &
			\rotatebox[origin=c]{90}{\tiny $(\Phi(\bx^k)-\Phi^*)/(\Phi(\bx^0)-\Phi^*)$} & \raisebox{-0.5\height}{\includegraphics[width=0.229\linewidth]{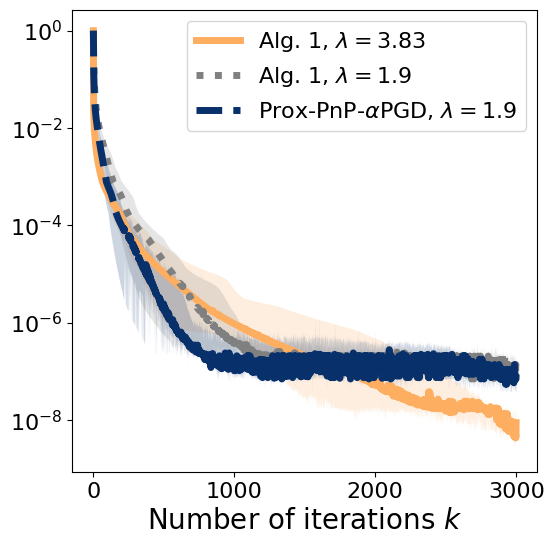}} &
			& \raisebox{-0.5\height}{\includegraphics[width=0.229\linewidth]{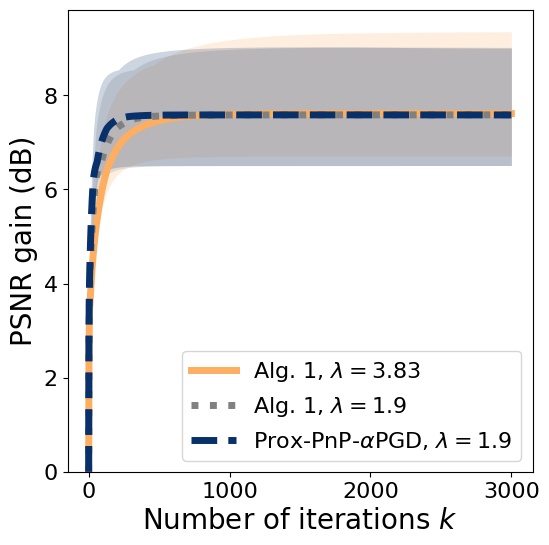}} \\
			\multicolumn{4}{c}{\footnotesize (a)~Deblurring} & \multicolumn{4}{c}{\footnotesize (b)~Super-resolution}
		\end{tabular}
		\caption{Results on deblurring ($\delta = 0.008$) and super-resolution (scale factor $s=2$, $\delta = 0.01$), with $\lambda=10$ and $\lambda=3.83$ respectively for Algorithm~\ref{alg:cp}. Normalized sub-optimality gap and PSNR gain over $x^0$ against iterations, where $\Phi^*$ is the smallest value of $\Phi$ reached by each method, $\Phi$ being defined with the value of $\lambda$ of each method. Curves: median over the set of images and kernels, the shaded area goes from the first to the third quartile.}
		\label{fig:pnp_curves}
	\end{figure}

\begin{figure}[t]
		\centering
		\setlength{\tabcolsep}{1pt}
		\begin{tabular}{@{}ccccc@{}}
			& \footnotesize Ground truth & \footnotesize Observation & \footnotesize Algorithm~\ref{alg:cp} & \footnotesize Prox-PnP-$\alpha$PGD \\
			\rotatebox[origin=c]{90}{\footnotesize (a)~Deblurring} &
			\raisebox{-0.5\height}{\includegraphics[width=0.18\linewidth]{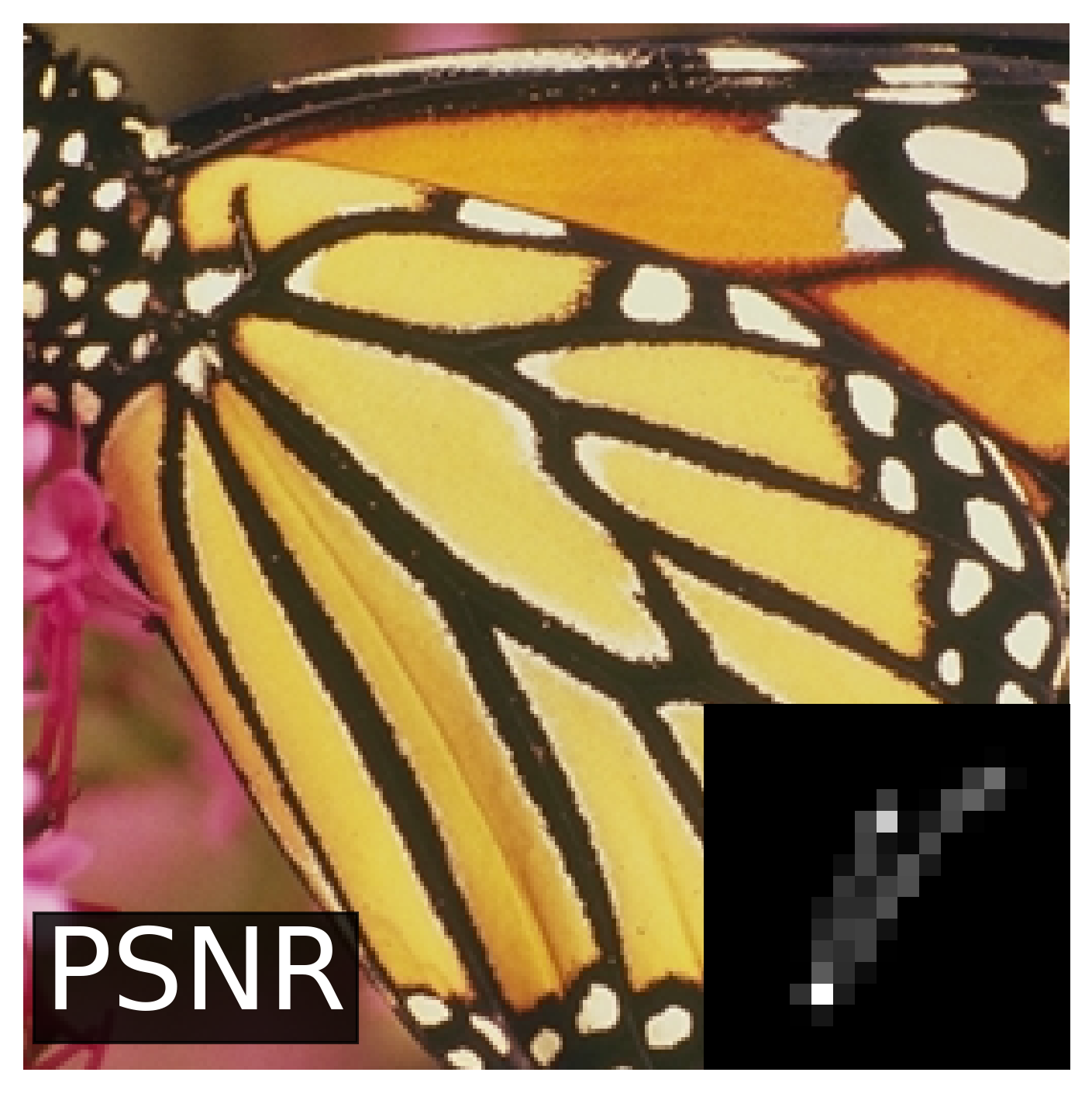}} &
			\raisebox{-0.5\height}{\includegraphics[width=0.18\linewidth]{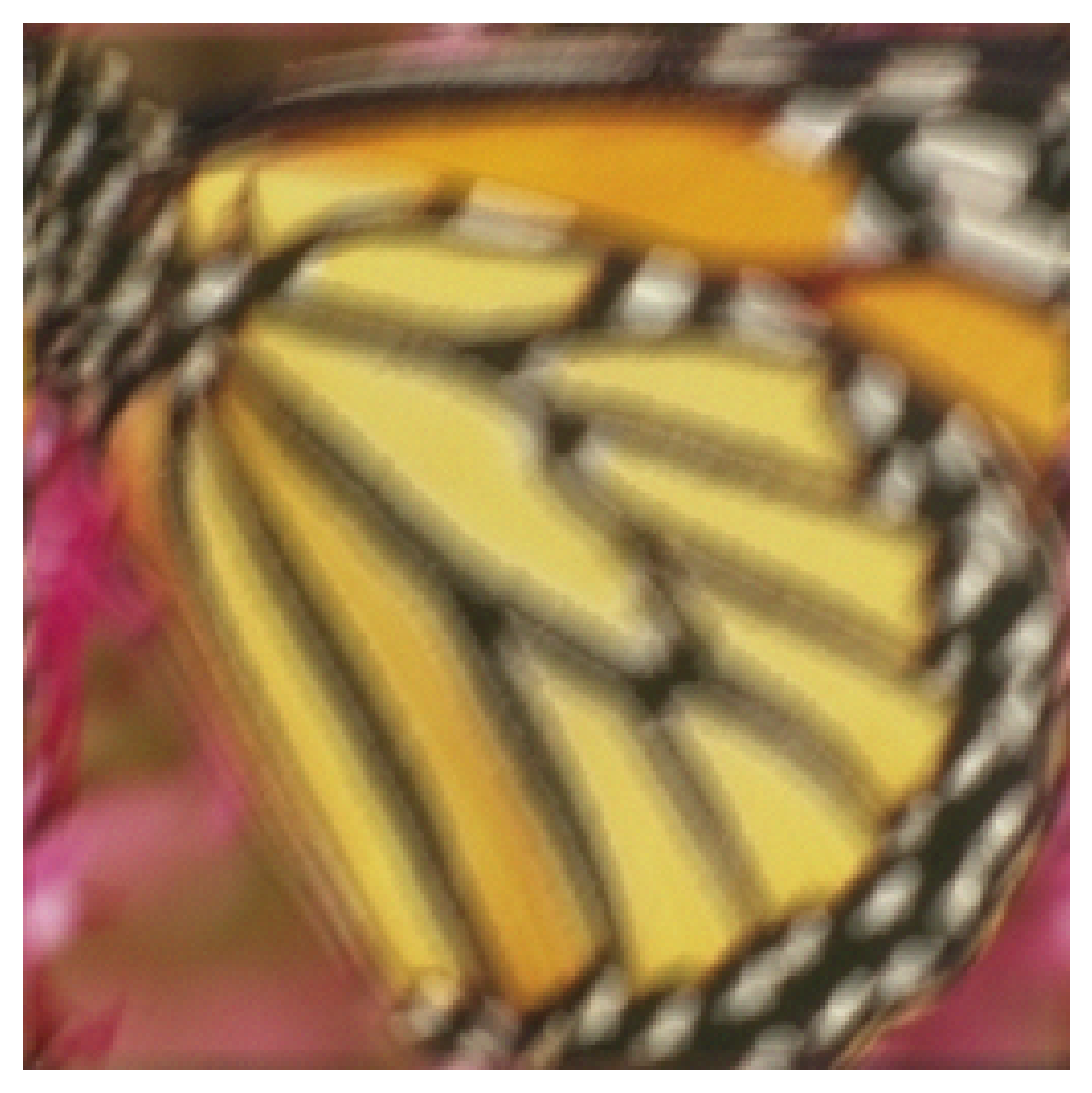}} &
			\raisebox{-0.5\height}{\includegraphics[width=0.18\linewidth]{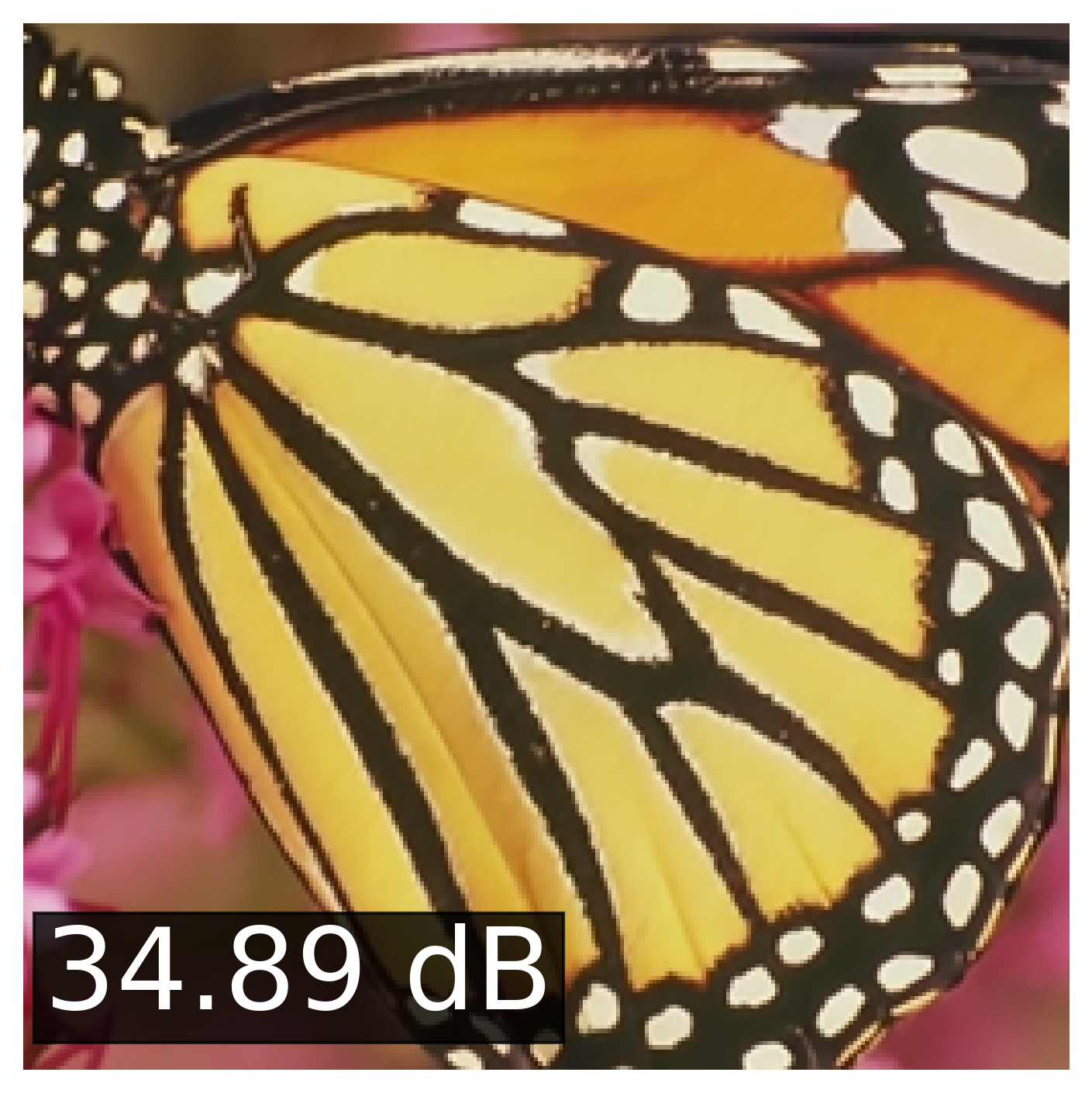}} &
			\raisebox{-0.5\height}{\includegraphics[width=0.18\linewidth]{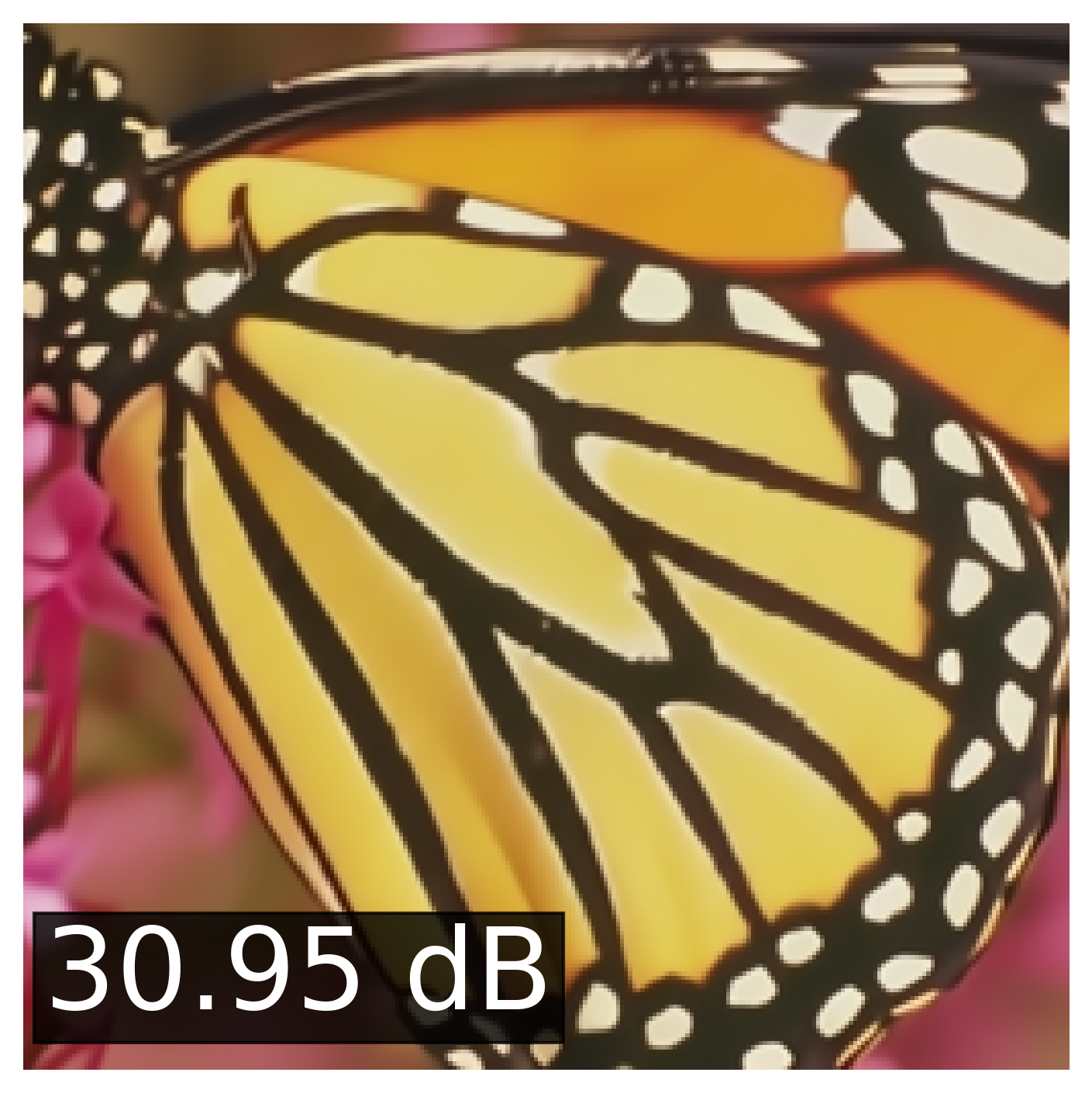}} \\[2pt]
			\rotatebox[origin=c]{90}{\footnotesize (b)~Super-res.} &
			\raisebox{-0.5\height}{\includegraphics[width=0.18\linewidth]{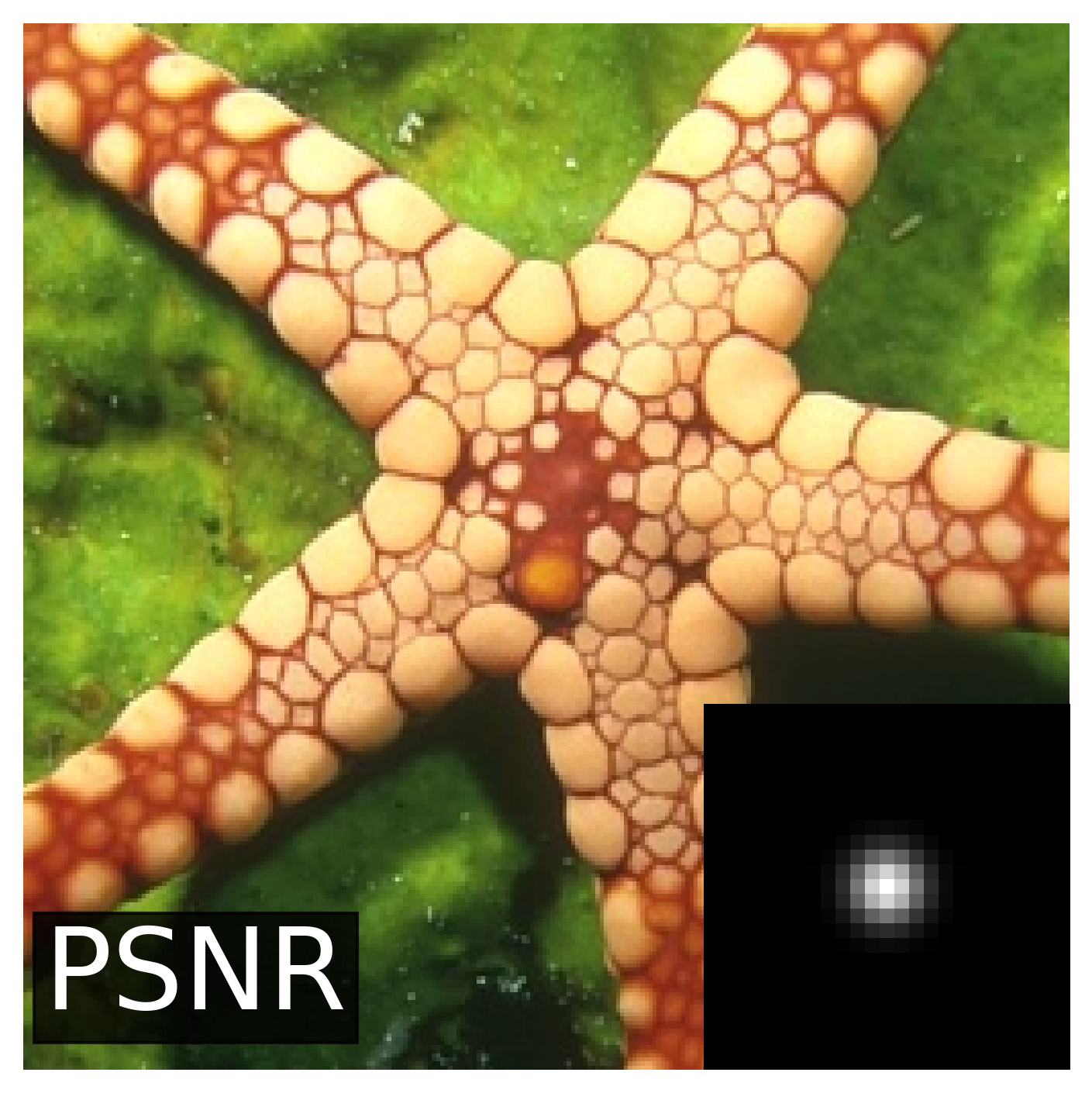}} &
			\raisebox{-0.5\height}{\includegraphics[width=0.18\linewidth]{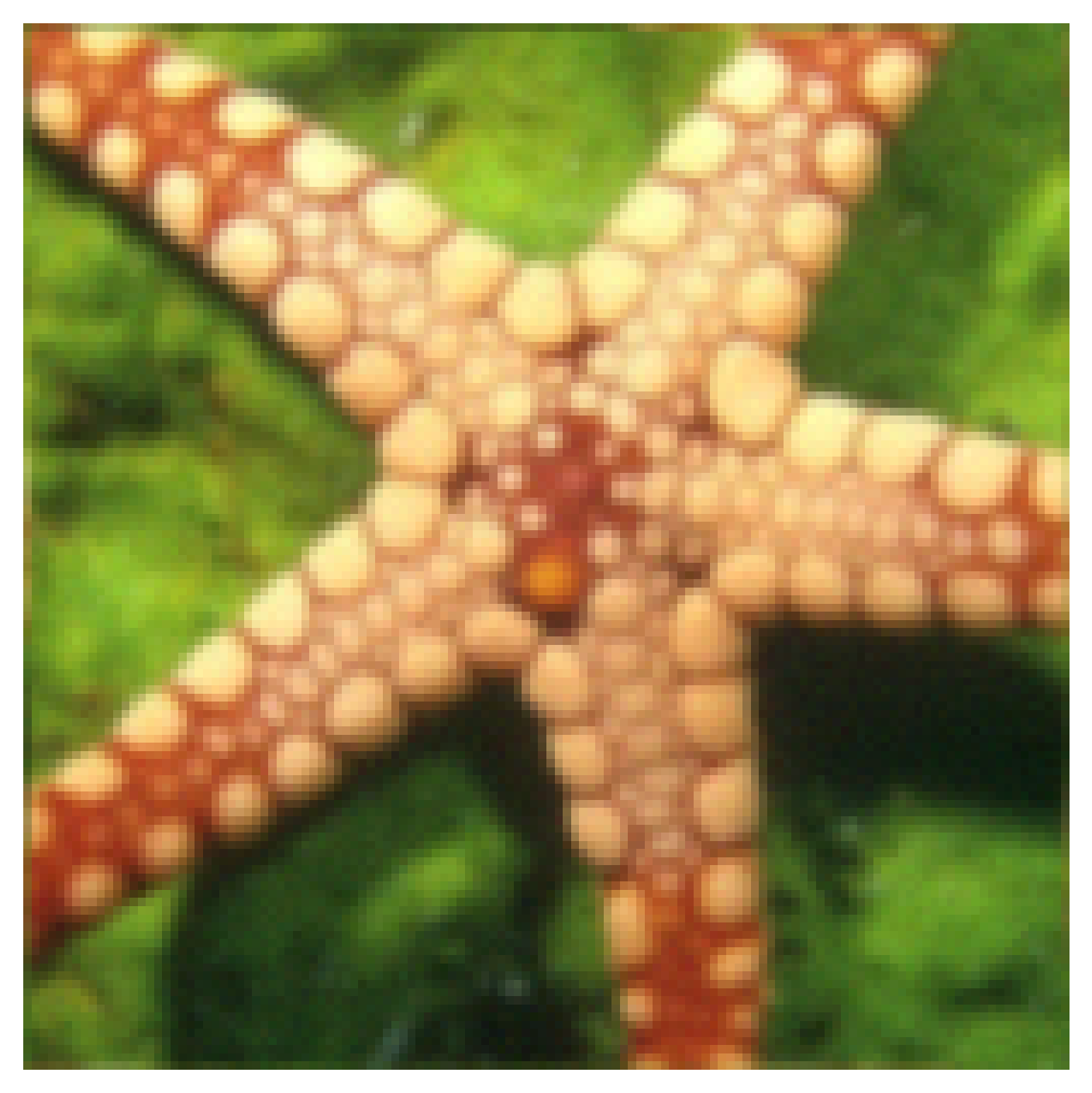}} &
			\raisebox{-0.5\height}{\includegraphics[width=0.18\linewidth]{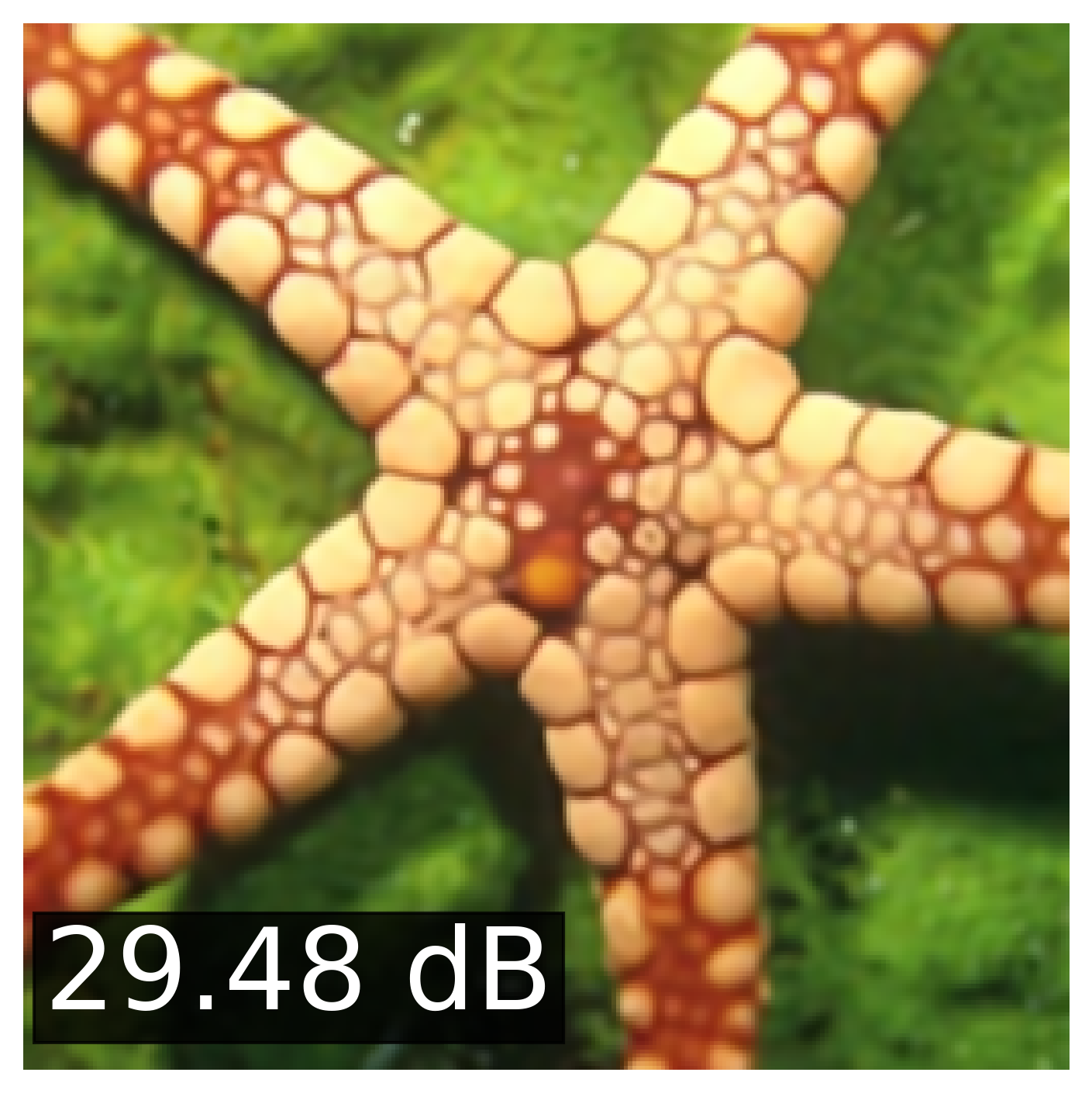}} &
			\raisebox{-0.5\height}{\includegraphics[width=0.18\linewidth]{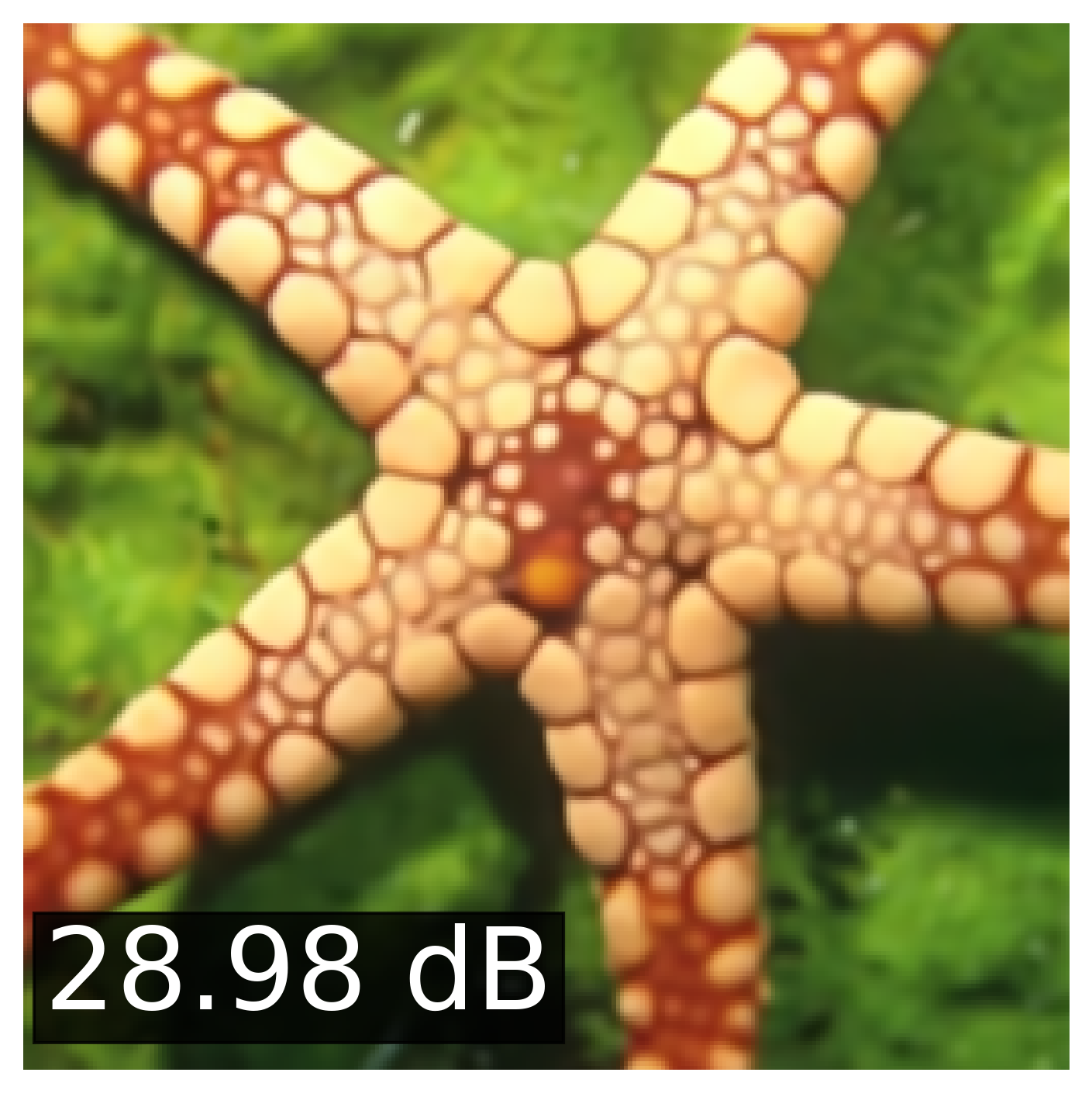}}
		\end{tabular}

		\caption{Images obtained for deblurring (top, $\delta = 0.008$) and super-resolution (bottom, $s=2$, $\delta = 0.01$), with $\lambda=10$ and $\lambda=3.83$ respectively for Algorithm~\ref{alg:cp}. The blur kernel is shown in the ground truth image.}
		\label{fig:pnp_images}
	\end{figure}

	We tune $\lambda$ on Set3C among the values allowed by their guarantees (Figure~\ref{fig:pnp_lambda}). For Prox-PnP-$\alpha$PGD, we take $\alpha=0.51$ and $\lambda\in\{1,1.5,1.9\}$, below the largest value $1/(\rho\norm{A}^2)=2$ allowed by~\cite{hurault2024convergent} (here $\norm{A}=1$, after rescaling $A$ and $b$ for super-resolution). For our Algorithm~\ref{alg:cp}, we take $\theta=1$, $\sigma=\lambda$, $\lambda\in[1.9,10]$ and the largest $\alpha$ allowed by~\eqref{eq:pnp_lambda} up to a factor $0.999$, so that $\alpha$ is not tuned (for $\lambda=1.9$ we take $\alpha=2/3$, for which~\eqref{eq:pnp_lambda} gives the same bound $2$ as~\cite{hurault2024convergent}). We run $1500$ iterations for deblurring and $3000$ for super-resolution, and up to $5000$ for the largest values of $\lambda$, for which $\alpha$ is small. Running both methods for $5000$ iterations with $\lambda=1.9$ changes their mean PSNR by less than $0.01$~dB, so the gain of Algorithm~\ref{alg:cp} does not come from more iterations but from larger $\lambda$.\footnote{5 image-kernel pairs were omitted from Figs.~\ref{fig:pnp_lambda} and~\ref{fig:pnp_curves} as Algorithm~\ref{alg:cp} diverged for $\lambda=10$.
	This is due to the denoiser of \cite{hurault2022proximal} not being $\rho$-weakly convex at these points, not to our theory.}
	As expected, Algorithm~\ref{alg:cp} achieves a higher PSNR than Prox-PnP-$\alpha$PGD because it allows larger values of $\lambda$ on these problems that have low noise level.
	This comes, however, at the price of more iterations (Figure~\ref{fig:pnp_curves}) as the relaxation step on the primal step~\eqref{eq:cp_relax} with a
	small $\alpha$ slows down the algorithm (see Section~\ref{sec:pnp}).
	Figure~\ref{fig:pnp_images} illustrates this gain qualitatively on two images.

\section{Conclusion}
In the weakly convex-strongly concave setting, we have shown that bounded sequences of the CP method converge to critical points of $\Phi$ when $\alpha=1$ and $\Phi$ is semi-algebraic, for any extrapolation parameter $\theta\geq 0$ on the dual variable. Introducing a relaxation parameter $\alpha$ we broadened the applicability of PnP methods for inverse problems. Whether the convergence of the full sequence holds for any relaxation parameter and beyond semi-algebraic functions remains open.

	\paragraph{Acknowledgements.} The image restoration experiments presented in this paper were carried out using the PlaFRIM experimental testbed, supported by Inria, CNRS (LaBRI and IMB), Universit\'e de Bordeaux, Bordeaux INP and Conseil R\'egional d'Aquitaine (see \url{https://www.plafrim.fr}).

\paragraph{AI use declaration.} Generative AI tools were used to assist with writing, language polishing, proofreading, and generating code. The authors take full responsibility for the content of the paper.

	\bibliographystyle{splncs04}
	\bibliography{biblio}

	\appendix
	\section{Background on variational analysis}\label{app:background}
	{
	Since $g$ is nonconvex, the functions $\Phi$ and $\la$ defined in~\eqref{eq:min_pb} and~\eqref{eq:minmax_pb} are nonconvex w.r.t. $x$. We therefore recall the notions of subdifferential for nonconvex functions that are used throughout the paper.

	\begin{definition}[Subdifferentials]
		\label{def:subdiff}
		Let $h : \R^d \to \bR$ be proper and $x \in \dom(h)$. The Fr\'echet subdifferential of $h$ at $x$ is defined as
		\[
		\hat{\partial} h(x) := \left\{ \xi \in \R^d :
		\liminf_{z \to x,\, z \neq x} \frac{h(z) - h(x) - \langle \xi, z-x \rangle}{\norm{z-x}}
		\geq 0 \right\},
		\]
		and the limiting subdifferential of $h$ at $x$ is defined as
		\begin{multline*}
			\partial h(x) := \left\{ \xi \in \R^d : \exists\, (x^j)_{j\in\N},\ (\xi^j)_{j\in\N}
			\text{ with } \xi^j \in \hat{\partial} h(x^j)\right.\\
			\text{ s.t. }
			\left. x^j \to x,\ h(x^j) \to h(x),\ \xi^j \to \xi \text{ as } j \to +\infty \right\}.
		\end{multline*}
		We set $\partial h(x) = \emptyset$ for $x \notin \dom(h)$ and
		$\crit h := \{ x \in \R^d : 0 \in \partial h(x) \}$.
	\end{definition}

	If $h$ is convex the Fr\'echet and limiting subdifferentials coincide.  In our convergence analysis we will need the following sum rule.

	\begin{proposition}[Sum rule~\cite{rockafellar1998variational}]\label{prop:sum_rule}
		Let $h : \R^d \to \bR$ be proper and l.s.c., let $m : \R^n \to \R$ be
		continuously differentiable ($C^1$), and let $A : \R^d \to \R^n$ be a bounded linear operator. Then, for every $x \in \operatorname{dom}(h)$, the function $\phi := h + m \circ A$ has the limiting subdifferential
		\begin{equation}\label{eq:sum_rule}
			\partial \phi(x) = \partial h(x) + A^T \nabla m(Ax).
		\end{equation}
	\end{proposition}

	We now state the three-point inequality, which is the main tool used to estimate the decrease produced by the proximal steps~\eqref{eq:cp_dual} and~\eqref{eq:cp_primal}.

	\begin{proposition}[3-points inequality~\cite{hurault2024convergent}]\label{prop:three_point}
		\ Let $h: \R^d \to \bar{\R}$ be proper, l.s.c. and weakly or strongly convex with modulus $M$. For $z^+ \in \prox{h}(z)$ and $x \in \dom(h)$ we have:
		$h(x) + 1/2 \norm{x-z}^2 \geq h(z^+) + 1/2 \norm{z^+ - z}^2 + (1 \pm M)/2 \norm{x-z^+}^2,
		$ where $\pm$ is a $+$ sign (resp. $-$) if $h$ is strongly (resp. weakly) convex.
	\end{proposition}
	}

	\section{Proof of Lemma~\ref{lem:one_step} (One-step estimates)}\label{app:proof_one_step}

	\begin{proof}[Proof of Lemma~\ref{lem:one_step}]
		\begin{itemize}
			\item[(i)]
			Recall that $\bar{x}^{k} = \prox{\tau g} \left( x^k - \tau A^T y^{k+1}_{\theta} \right)$ which is single-valued since $g$ is $\rho$-weakly convex and $\tau\rho < 1$ . Then, applying the three-point inequality (Proposition~\ref{prop:three_point}) we establish
			\begin{equation}\label{eq:one_step_1}
				g(\bar{x}^k) \leq g(x^k) - \langle A(\bar{x}^k -x^k), y^{k+1}_{\theta} \rangle  - \left( \frac1\tau - \frac\rho2 \right)\norm{\bar{x}^k-x^k}^2.
			\end{equation}
			Since $g$ is $\rho$-weakly convex, it follows that $g(x) + \rho/2 \norm{x}^2$ is convex from which we deduce
			\begin{equation}\label{eq:one_step_2}
				g(x^{k+1}) \leq (1-\alpha)g(x^k) + \alpha g(\bar{x}^k) + \frac\rho2 \ \alpha(1-\alpha)\norm{\bar{x}^k-x^k}^2.
			\end{equation}
			Plugging~\eqref{eq:one_step_1} into~\eqref{eq:one_step_2} we get
			\begin{equation*}
				g(x^{k+1}) -g(x^k) \leq -\alpha \langle A(\bar{x}^k-x^k), y^{k+1}_{\theta} \rangle - \alpha\left( \frac1\tau - \rho + \frac{\alpha \rho}{2} \right)\norm{\bar{x}^k-x^k}^2.
			\end{equation*}
			The relaxation step~\eqref{eq:cp_relax} gives us $x^{k+1}-x^k=\alpha(\bar{x}^k-x^k)$ with which we deduce the result.

			\item[(ii)]
			Since $f^*$ is $\mu$-strongly convex, it follows that
			\begin{equation}\label{eq:one_step_3}
				f^*(y^{k+1}) \geq f^*(y^{k}) + \langle \xi^{k}, y^{k+1}-y^{k} \rangle + \frac{\mu}{2}\norm{y^{k+1}-y^{k}}^2 \quad \forall \xi^{k} \in \partial f^*(y^{k}).
			\end{equation}
			By first-order optimality conditions of the dual step~\eqref{eq:cp_dual} we have that
			\begin{equation}\label{eq:one_step_4}
				\xi^{k} = Ax^{k-1} - \frac{1}{\sigma}(y^{k}-y^{k-1}) \in \partial f^*(y^{k}).
			\end{equation}
			Plugging~\eqref{eq:one_step_4} into~\eqref{eq:one_step_3}, we obtain the result
			\begin{equation}\label{eq:one_step_5}
				f^*(y^{k+1}) - f^*(y^{k}) \geq \langle Ax^{k-1} -\frac{1}{\sigma}(y^k - y^{k-1}), y^{k+1} - y^k \rangle + \frac{\mu}{2}\norm{y^{k+1}-y^k}^2.
			\end{equation}

			\item[(iii)]
			Since $f^*$ is $\mu$-strongly convex, it follows that
			\begin{equation}\label{eq:one_step_6}
				f^*(y^{k}) \geq f^*(y^{k+1}) + \langle \xi^{k+1}, y^{k}-y^{k+1} \rangle + \frac{\mu}{2}\norm{y^{k}-y^{k+1}}^2 \quad \forall \xi^{k+1} \in \partial f^*(y^{k+1}).
			\end{equation}
			By first-order optimality conditions of the dual step~\eqref{eq:cp_dual} we have that
			\begin{equation}\label{eq:one_step_7}
				\xi^{k+1} = Ax^{k} - \frac{1}{\sigma}(y^{k+1}-y^{k}) \in \partial f^*(y^{k+1}).
			\end{equation}
			Plugging~\eqref{eq:one_step_7} into~\eqref{eq:one_step_6} we get
			\begin{equation}\label{eq:one_step_8}
				f^*(y^k) - f^*(y^{k+1}) \geq \langle Ax^k, y^k-y^{k+1} \rangle + \left( \frac{1}{\sigma} + \frac{\mu}{2} \right)\norm{y^k-y^{k+1}}^2.
			\end{equation}
			Summing relations~\eqref{eq:one_step_8} and~\eqref{eq:one_step_5}, we deduce
			\begin{equation*}
				\langle A(x^k-x^{k-1}) + \frac{1}{\sigma}(y^{k} - y^{k-1}), y^{k+1} - y^k \rangle  \geq \left( \frac{1}{\sigma} + \mu \right)\norm{y^{k+1}-y^k}^2,
			\end{equation*}
			which is equivalent to
			\begin{equation*}
				\langle  y^{k} - y^{k-1} + \sigma A(x^k-x^{k-1}), y^{k+1} - y^k \rangle \geq ( 1 + \mu\sigma)\norm{y^{k+1}-y^k}^2.
			\end{equation*}
		\end{itemize}
	\end{proof}

	\section{Proof of Lemma~\ref{lem:nu} (Well-definedness and bounds for the perturbation $\nu_k$)}\label{app:proof_nu}

	\begin{proof}[Proof of Lemma~\ref{lem:nu}]
		Before proving each item of this lemma, we recall the perturbation $\nu^2_k$, defined in \eqref{eq:nu} for all $k\in\N$ by
		\begin{equation*}
			\nu_k^2=\frac{\cte}{\sigma}\norm{y^k-y^{k-1}+\sigma A(x^k-x^{k-1})}^2
			-2\g_f(x^k,y^k),
		\end{equation*}
		where $\cte > 0$ satisfies~\eqref{eq:stepsize_condition} and $\g_f(x^k,y^k) = f(Ax^k) + f^*(y^k) - \langle Ax^k,y^k \rangle$ denotes the Fenchel-Young gap of the function $f \circ A$.

		\begin{itemize}
			\item[(i)] We know that $\g_f \geq 0$ by definition. Since $f^*$ is $\mu$-strongly convex and by first-order optimality conditions of the dual step~\eqref{eq:cp_dual}, it follows that
			\begin{equation}\label{eq:nu_1}
				f^*(y) - f^*(y^k) \geq \langle Ax^{k-1} - \frac{1}{\sigma}(y^k -y^{k-1}), y -y^k \rangle + \frac{\mu}{2}\norm{y-y^k}^2.
			\end{equation}
			Rewriting the Fenchel-Young gap with $f(Ax^k)=\sup_{y \in \R^n}  \langle Ax^k,y \rangle - f^*(y)$ and plugging~\eqref{eq:nu_1}, we deduce
			\begin{align}\label{eq:nu_2}
				\g_f(x^k,y^k) &= \sup_{y \in \R^n} \left( \langle Ax^k,y-y^k \rangle - f^*(y) + f^*(y^k) \right) \notag \\
				&\leq \sup_{y \in \R^n} \left( \langle A(x^k-x^{k-1}) +\frac{1}{\sigma}(y^k-y^{k-1}), y-y^k \rangle - \frac{\mu}{2}\norm{y-y^k}^2 \right) \notag \\
				&= \frac{1}{2\mu\sigma^2}\norm{y^k -y^{k-1} + \sigma A(x^k-x^{k-1})}^2,
			\end{align}
			where the last equality is obtained by computing the supremum on $y$.%
			\item[(ii)]
			The upper bound is immediate, since $\g_f \geq 0$ by definition. Let us prove $\nu_k^2 \geq \tfrac{\cte \mu \sigma-1}{\mu\sigma^2} \norm{y^k-y^{k-1} +\sigma A(x^k-x^{k-1})}^2 $. From equation~\eqref{eq:nu_2}, we have
			\begin{equation*}
				-\frac{1}{\mu\sigma^2}\norm{y^k - y^{k-1} + \sigma A(x^k -x^{k-1})}^2 \leq -2\g_f(x^k,y^k).
			\end{equation*}
			Then, by  definition  of $\nu_k^2$(see equation~\eqref{eq:nu}) we get
			\begin{align}
				\nu_k^2 &\geq \frac{\cte}{\sigma}\norm{y^k-y^{k-1}+\sigma A(x^k-x^{k-1})}^2  -\frac{1}{\mu\sigma^2}\norm{y^k - y^{k-1} + \sigma A(x^k -x^{k-1})}^2. \notag \\
				&=\frac{\cte \mu\sigma -1}{\mu\sigma^2}\norm{y^k - y^{k-1} + \sigma A(x^k -x^{k-1})}^2. \label{eq:nu_3}
			\end{align}
			\item [(iii)]%
			From Lemma~\ref{lem:one_step}-item~\ref{lem:one_step_iii} and Cauchy-Schwarz we get
			\begin{align*}
				(1 + \mu\sigma)\norm{y^{k+1}-y^k}^2 &\leq \langle y^k -y^{k-1} + \sigma A(x^k - x^{k-1}), y^{k+1} - y^k \rangle \\
				&\leq \norm{y^k -y^{k-1} + \sigma A(x^k - x^{k-1})}\norm{y^{k+1} - y^k}.
			\end{align*}
			If $y^{k+1}=y^k$, the result is straightforward. Otherwise, we get
			\begin{equation}\label{eq:nu_4}
				\norm{y^{k+1}-y^k} \leq \frac{1}{1+\mu\sigma}\norm{y^k -y^{k-1} + \sigma A(x^k - x^{k-1})}.
			\end{equation}
			To conclude, we use the lower bound~\eqref{eq:nu_3} which we plug into~\eqref{eq:nu_4} and, since $\cte \mu\sigma>1$, we deduce
			\begin{equation*}
				\norm{y^{k+1}-y^k} \leq \frac{\sigma \sqrt{\mu}}{ (1+\mu\sigma)\sqrt{\cte \mu\sigma -1 } } \nu_k.
			\end{equation*}
		\end{itemize}
	\end{proof}

	\section{Proof of Proposition~\ref{prop:conditions}}\label{app:proof_conditions}

	The objective of Proposition~\ref{prop:conditions} is to check that  the iterates $(x^{k})_{k \in \N}$ given by the Algorithm~\ref{alg:cp} and the perturbation sequence $(\nu_k)_{k \in \N}$ defined in~\eqref{eq:nu} satisfy the Conditions~\ref{cond:descent},~\ref{cond:relative_error}, and~\ref{cond:continuity} of
	Definition~\ref{def:descent_sequence}.

	\subsection{Proof of Proposition~\ref{prop:conditions}(i)}

	\begin{proof}
		Let $\cte>0$ satisfy~\eqref{eq:stepsize_condition} (such $\cte$ exist, see Section~\ref{sec:stepsizes}) and let $\nu_k^2$ be defined by~\eqref{eq:nu}.
			We recall that we denote $\e^k := \Phi(x^k) + \frac{1}{2}\nu_k^2$, as introduced in Section~\ref{sec:convergence}. We compute the difference $\e^{k+1}-\e^k$ as follows:
		\begin{align} \label{eq:conditions_1}
			&\e^{k+1} - \e^k =  g(x^{k+1}) - g(x^k) - f^*(y^{k+1}) + f^*(y^k) + \langle Ax^{k+1}, y^{k+1} \rangle - \langle Ax^{k}, y^{k} \rangle \notag \\
			&+\frac{\cte}{2\sigma}\left( \norm{y^{k+1}-y^{k} +\sigma A(x^{k+1} -x^{k})}^2 - \norm{y^{k}-y^{k-1} +\sigma A(x^{k} -x^{k-1})}^2\right).
		\end{align}

		In the remainder of this proof we bound~\eqref{eq:conditions_1} until it  fulfills~\eqref{cond:descent}.
		We split this task into three steps for clarity.

		\paragraph{Step 1.} Bounds for $g(x^{k+1}) - g(x^k)$, $-f^*(y^{k+1}) + f^*(y^k)$, $\langle Ax^{k+1}, y^{k+1} \rangle - \langle Ax^{k}, y^{k} \rangle$, and $\norm{y^{k+1}-y^{k} +\sigma A(x^{k+1} -x^{k})}^2$.

		From Lemma~\ref{lem:one_step}, we get :
		\begin{align*}
			g(x^{k+1}) - g(x^k) \leq& - \langle A\left(x^{k+1}-x^k\right), y^{k+1}_{\theta} \rangle - \frac{2-(2-\alpha)\tau\rho}{2\alpha\tau } \norm{x^{k+1}-x^k}^2, \\
			-f^*(y^{k+1}) + f^*(y^k) \leq& - \langle Ax^{k-1}, y^{k+1}-y^k \rangle + \frac{1}{\sigma}\langle y^k -y^{k-1}, y^{k+1} -y^k \rangle \\
			&- \frac{\mu}{2}\norm{y^{k+1}-y^k}^2.
		\end{align*}
		Additionally, we have
		\begin{align*}
			\langle Ax^{k+1}, y^{k+1} \rangle - \langle Ax^{k}, y^{k} \rangle =& \langle A\left(x^{k+1}-x^k\right), y^{k+1} \rangle + \langle Ax^k, y^{k+1}-y^k \rangle \quad \text{and} \\
			\norm{y^{k+1}-y^{k} +\sigma A(x^{k+1} -x^{k})}^2 =& \norm{y^{k+1}-y^k}^2 + 2\sigma \langle A\left(x^{k+1}-x^k\right), y^{k+1} -y^k \rangle \\
			&+ \sigma^2 \norm{A\left(x^{k+1}-x^k\right)}^2.
		\end{align*}
		Plugging the last four relations into~\eqref{eq:conditions_1} and recalling that $y^{k+1}_{\theta}=y^{k+1}+\theta(y^{k+1}-y^k)$ from~\eqref{eq:cp_extrap}, we get
		\begin{align} \label{eq:conditions_2}
			&\e^{k+1} - \e^{k} \leq  - \frac{\cte}{2\sigma}\norm{y^k-y^{k-1}+\sigma A(x^k-x^{k-1})}^2 + \frac{\cte - \mu\sigma}{2\sigma} \norm{y^{k+1}-y^k}^2 \notag\\
			&+\frac{1}{\sigma} \langle y^k-y^{k-1} + \sigma A(x^k-x^{k-1}), y^{k+1}-y^k \rangle + \underbrace{(\cte - \theta)\langle A\left(x^{k+1}-x^k\right),y^{k+1}-y^k\rangle}_{A_1} \notag \\
			&- \frac{2-(2-\alpha)\tau\rho}{2\alpha\tau} \norm{x^{k+1}-x^k}^2+\frac{\cte \sigma}{2}\norm{A\left(x^{k+1}-x^k\right)}^2.
		\end{align}
		\paragraph{Step 2.}
		We start this step by rewriting the three first terms of~\eqref{eq:conditions_2} as
		\begin{align*}
			&\frac{\cte - \mu\sigma}{2\sigma}\norm{y^{k+1}-y^k}^2 + \frac{1}{\sigma} \langle y^k-y^{k-1} + \sigma A(x^{k}-x^{k-1}), y^{k+1}-y^k \rangle \\
			&\quad - \frac{\cte}{2\sigma}\norm{y^k-y^{k-1} + \sigma A (x^k-x^{k-1})}^2 \\
			&= A_2 + A_3 - \frac{\cte}{2\sigma}\norm{y^k-y^{k-1} + \sigma A(x^k-x^{k-1}) -(1+\mu\sigma)\left(y^{k+1}-y^k\right)}^2,
		\end{align*}
		where
		\begin{align*}
			A_2 &:= -\frac{(2+\mu\sigma)(\cte \mu\sigma -1)}{2\sigma}\norm{y^{k+1}-y^k}^2, \\
			A_3 &:= \frac{1-\cte(1+\mu\sigma)}{\sigma} \langle y^k-y^{k-1} +\sigma A(x^k-x^{k-1}) -(1+\mu\sigma)(y^{k+1}-y^k), y^{k+1} -y^k \rangle.
		\end{align*}
		Then, by Lemma~\ref{lem:one_step}-item~\ref{lem:one_step_iii} and the fact that $\cte\mu\sigma>1$ from~\eqref{eq:stepsize_condition}, we deduce that $A_3 \leq 0$. Next, summing $A_1$ and $A_2$ we obtain
		\begin{align*}
			&-\frac{(2+\mu\sigma)(\cte \mu\sigma-1)}{2\sigma}\norm{y^{k+1}-y^k}^2 + (\cte - \theta)\langle A\left(x^{k+1}-x^k\right), y^{k+1}-y^k \rangle \\
			=\;&-\frac{(2+\mu\sigma)(\cte \mu\sigma-1)}{2\sigma}\norm{y^{k+1}-y^k -\frac{\sigma(\cte - \theta)}{(2+\mu\sigma)(\cte\mu\sigma-1)} A\left(x^{k+1}-x^k\right)}^2 \\
			&+ \frac{\sigma(\cte - \theta)^2}{2(2+\mu\sigma)(\cte \mu\sigma-1)}\norm{A\left(x^{k+1}-x^k\right)}^2.
		\end{align*}
		To finish this step, we plug
		the last two relations into~\eqref{eq:conditions_2} to deduce
		\begin{align}\label{eq:conditions_3}
			&\e^{k+1} - \e^{k} \leq - \left( \frac{2-(2-\alpha)\tau\rho}{2\alpha\tau} - \frac{\sigma \norm{A}^2}{2}\left( \cte + \frac{(\cte -\theta)^2}{(2+\mu\sigma)(\cte\mu\sigma-1)} \right) \right)\norm{x^{k+1}-x^k}^2 \notag \\
			&-\frac{\cte}{2 \sigma}\norm{y^k-y^{k-1}+\sigma A(x^k-x^{k-1}) -(1+\mu\sigma)\left(y^{k+1}-y^k\right)}^2 \notag \\
			&-\frac{(2 + \mu\sigma)(\cte \mu\sigma-1)}{2\sigma}\norm{y^{k+1}-y^k -\frac{\sigma(\cte - \theta)}{(2+\mu\sigma)(\cte \mu\sigma-1)} A\left(x^{k+1}-x^k\right)}^2.
		\end{align}
		Recalling that the step-sizes verify
		\begin{equation*}
			\alpha\tau\sigma \norm{A}^2 \left( \cte + \frac{(\cte - \theta)^2}{(2+\mu\sigma)(\cte \mu\sigma-1)} \right) < 2 - (2-\alpha)\tau\rho,
		\end{equation*}
		which is equivalent to
		\begin{equation*}
			\frac{2-(2-\alpha)\tau\rho}{2\alpha\tau} - \frac{\sigma \norm{A}^2}{2}\left( \cte + \frac{(\cte -\theta)^2}{(2+\mu\sigma)(\cte\mu\sigma-1)} \right) > 0.
		\end{equation*}
		Note that this already exhibits a decreasing behavior for the difference $\e^{k+1} - \e^k$. It remains, however,
		to verify the sufficient decrease property~\eqref{cond:descent} required by the
		abstract convergence result we rely on (see Definition~\ref{def:descent_sequence}).

		\paragraph{Step 3.} The goal of this step is to show that~\eqref{eq:conditions_3}
		yields the sufficient decrease property~\eqref{cond:descent}. To this end, we first
		rewrite $y^k-y^{k-1}+\sigma A(x^k-x^{k-1})$ as follows.
		\begin{align}\label{eq:conditions_4}
			&y^k-y^{k-1} + \sigma A(x^k-x^{k-1}) \notag \\
			=\;& y^k - y^{k-1} + \sigma A(x^k - x^{k-1}) - (1 +\mu\sigma)\left(y^{k+1}-y^k\right) \notag \\
			&+(1 + \mu\sigma)\left( y^{k+1} - y^k - \frac{\sigma(\cte -\theta)}{(2 + \mu\sigma)(\cte \mu\sigma -1)} A\left(x^{k+1}-x^k\right)\right) \notag \\
			&+ \frac{\sigma(1+\mu\sigma)(\cte - \theta)}{(2+\mu\sigma)(
				\cte \mu\sigma-1)} A\left(x^{k+1}-x^k\right).
		\end{align}
		Now, for any $a,b,c\in\mathbb{R}$ one has
		$(a+b+c)^{2}\le 3(a^{2}+b^{2}+c^{2})$, and thus $\norm{a+b+c}^2\le 3(\norm{a}^2+\norm{b}^2+\norm{c}^2)$ for vectors by the triangle inequality.
		With the help of this inequality, from~\eqref{eq:conditions_4} we deduce that for all $c_1\geq 0$:
		\begin{align}\label{eq:conditions_5}
			&-c_1 \norm{x^{k+1}-x^k}^2 - c_1 \norm{y^k-y^{k-1} + \sigma A(x^k-x^{k-1})}^2 \geq \notag \\
			&-c_1 \left( 1 + \frac{3\sigma^2(1+\mu\sigma)^2(\cte-\theta)^2\norm{A}^2}{(2+\mu\sigma)^2(\cte\mu\sigma-1)^2} \right) \norm{x^{k+1}-x^k}^2 \notag \\
			&- 3 c_1 (1 + \mu\sigma)^2 \norm{y^{k+1} - y^k - \frac{\sigma(\cte -\theta)}{(2 + \mu\sigma)(\cte\mu\sigma -1)} A\left(x^{k+1}-x^k\right)}^2 \notag \\
			&- 3 c_1 \norm{(y^k - y^{k-1} + \sigma A(x^k - x^{k-1}) - (1 +\mu\sigma)\left(y^{k+1}-y^k\right))}^2.
		\end{align}
		We now choose a specific value for the constant $c_1$ within relation~\eqref{eq:conditions_5} to bound~\eqref{eq:conditions_3} and obtain the sufficient decrease property~\eqref{cond:descent}. This is possible because the three norms within the right hand-side of~\eqref{eq:conditions_5} and~\eqref{eq:conditions_3} are the same up to multiplicative coefficients. Fixing $c_1$ as
		\begin{equation*}
			c_1 := \min \left( \frac{\frac{2-(2-\alpha)\tau\rho}{2\alpha\tau} - \frac{\sigma \norm{A}^2}{2}\left( \cte + \frac{(\cte-\theta)^2}{(2+\mu\sigma)(\cte\mu\sigma-1)} \right)}{1 + \frac{3\sigma^2(1+\mu\sigma)^2(\cte - \theta)^2\norm{A}^2}{(2+\mu\sigma)^2(\cte \mu\sigma-1)^2}} , \frac{(2 + \mu \sigma)(\cte \mu\sigma -1)}{6\sigma(1+\mu\sigma)^2} ,  \frac{\cte}{6 \sigma} \right).
		\end{equation*}
		we indeed obtain the bound
		\begin{equation}\label{eq:conditions_6}
			\e^{k+1} - \e^{k} \leq -c_1\left( \norm{x^{k+1} -x^k}^2 + \norm{y^k-y^{k-1} + \sigma A(x^k-x^{k-1})}^2 \right).
		\end{equation}
		Since $\nu_k^2 \leq \frac{\cte}{\sigma}\norm{y^k-y^{k-1}+\sigma A(x^k-x^{k-1})}^2$ by Lemma~\ref{lem:nu}-item~\ref{lem:nu_ii}, we thus have
		\begin{align*}
			c_1\left( \norm{x^{k+1} -x^k}^2 + \norm{y^k-y^{k-1} + \sigma A(x^k-x^{k-1})}^2 \right)&\leq \e^{k} - \e^{k+1}\\
			c_1\left( \norm{x^{k+1} -x^k}^2 + \frac{\sigma}{\cte}\nu_k^2\right)&\leq \e^{k} - \e^{k+1}.
		\end{align*}
		Therefore, recalling that $\e^k = \Phi(x^k) + \frac{1}{2}\nu^2_k$ the sufficient decrease property~\eqref{cond:descent} is fulfilled with $\eta_1:=c_1\min\{1,\sigma/\cte\}$.
	\end{proof}

	\subsection{Proof of Proposition~\ref{prop:conditions}--item~\ref{prop:conditions_ii}}

	Before starting the proof of this item, we recall the following well-known result, which allows us to interchange the components of the differential of a function with those of its conjugate.
	\begin{proposition}[Inversion rule for subgradient relations~\cite{rockafellar1998variational}]\label{prop:inversion}
		Let $h$ be a proper, l.s.c., and convex function with $h^*$ its convex conjugate. One has
		\begin{equation*}
			v \in \partial h(x) \quad \Longleftrightarrow \quad x \in \partial h^*(v).
		\end{equation*}
	\end{proposition}

	\begin{proof}
		Let us start by characterizing the elements of $\partial \Phi(\bx^k)$ where we recall that $\bx^k$ is the primal step~\eqref{eq:cp_primal} of Algorithm~\ref{alg:cp}. To this end, noting that $f \circ A$ is differentiable then we can use the sum rule given in Proposition~\ref{prop:sum_rule} so we have that $\partial \Phi(\bx^k) = \partial g(\bx^k) + A^T \nabla f(A\bx^k)$ where $\partial g(\bx^k) \ni 1/\tau ~ (x^k - \bx^k) - A^T y^{k+1}_{\theta}$. So we have the next characterization
		\begin{equation*}
			\frac{1}{\tau}(x^k - \bx^k) + A^T(\nabla f(A\bx^k) - y^{k+1}_{\theta}) \in \partial \Phi(\bx^k)
		\end{equation*}
		which is equivalent to
		\begin{equation}
			\underbrace{\frac{1}{\tau}(x^k - \bx^k) + A^T\left(~(\nabla f(A\bx^k) -\nabla f(Ax^k)) + (\nabla f(Ax^k) - y^{k+1}_{\theta})\right)}_{=: \bxi^k} \in \partial \Phi(\bx^k).
		\end{equation}
		Next, we will bound $\norm{\bxi^k}$. Recalling that $y^{k+1}_{\theta} = y^{k+1} + \theta(y^{k+1} - y^k)$ and using the triangle inequality we get
		\begin{align}\label{eq:conditions_7}
			\norm{\bxi^k} \leq &\frac{1}{\tau}\norm{x^k - \bx^k} + \norm{A}\left( \norm{\nabla f(A\bx^k) - \nabla f(Ax^k)} + \norm{\nabla f(Ax^k) - y^{k+1}} \right) \notag \\
			&+ \norm{A}\theta\norm{y^{k+1}-y^k}
		\end{align}
				Recalling that $x^k - \bx^k = (x^k - x^{k+1})/\alpha$ due to relation~\eqref{eq:cp_relax} for $0 < \alpha \leq 1$, $\nabla f$ is $1/\mu$-Lipschitz, and $y^{k+1} = \nabla f(Ax^{k} - 1/\sigma~(y^{k+1}-y^k))$ which is deduced using the first-order optimality condition of the dual step~\eqref{eq:cp_dual} of Algorithm~\ref{alg:cp} along with the inversion rule of subgradients (Proposition~\ref{prop:inversion}). Then, thanks to these facts the inequality~\eqref{eq:conditions_7} becomes
		\begin{equation*}
			\norm{\bxi^k} \leq \left( \frac{1}{\tau \alpha} + \frac{\norm{A}^2}{\mu\alpha} \right) \norm{x^k - x^{k+1}} + \norm{A}\left(\frac{1}{\mu\sigma} + \theta \right)\norm{y^{k+1}-y^k}.
		\end{equation*}
		Invoking Lemma~\ref{lem:nu}-item \ref{lem:nu_iii} the last inequality becomes
		\begin{equation*}
			\norm{\bxi^k} \leq \left( \frac{1}{\tau \alpha} + \frac{\norm{A}^2}{\mu\alpha} \right) \norm{x^k - x^{k+1}} + \norm{A} \left(\frac{1}{\mu\sigma} + \theta \right) \frac{\sigma \sqrt{\mu}}{ (1+\mu\sigma)\sqrt{\cte\mu\sigma -1 } } \nu_k.
		\end{equation*}
		Taking $\eta_2^\alpha = \max\left( \tfrac{1}{\tau \alpha} + \tfrac{\norm{A}^2}{\mu\alpha}, \norm{A} \left(\tfrac{1}{\mu\sigma} + \theta \right) \frac{\sigma \sqrt{\mu}}{ (1+\mu\sigma)\sqrt{\cte\mu\sigma -1 } } \right)$ we have that
		\begin{equation*}
			\norm{\bxi^k} \leq \eta_2^\alpha \left( \norm{x^k - x^{k+1}} + \nu_k\right),
		\end{equation*}
		which concludes the proof.
	\end{proof}

	\subsection{Proof of Proposition~\ref{prop:conditions}--item~\ref{prop:conditions_iii}}
	We split the proof of item~\ref{prop:conditions_iii} into two parts. Before demonstrating that Condition~\ref{cond:continuity} holds, we first show the following property.

	\begin{property}\label{pty:vanishing_steps}
		Under the assumptions of Proposition~\ref{prop:conditions}, if $(x^k)_{k \in \N}$ has a cluster point, then $\nu_k\to 0$, $\norm{x^{k+1}-x^k}\to 0$, $\norm{y^{k+1}-y^k}\to 0$ and $\Phi(x^k)\to l\in\R$ as $k\to+\infty$.
	\end{property}

	\subsubsection{Proof of Property~\ref{pty:vanishing_steps}}
	\begin{proof}
		Recall that for all $k\in\N$, $\e^k = \Phi(x^k) + \frac{1}{2}\nu_k^2$. We begin by proving that $\e^k$ is bounded from below.  Let $(x^{k_j})_{j \in \N}$ be a subsequence of $(x^k)_{k \in \N}$ that converges towards some $x^\infty$.

		Recall that the sequence $\e^{k}$ satisfies Condition~\eqref{cond:descent}. It is therefore non-increasing, so that
		$\lim_{k \to +\infty} \e^{k}$ exists in $[-\infty, \e^1]$. Moreover, since
		$\nu_k^2 \geq 0$ we have $\Phi(x^{k_j})  \leq \e^{k_j}$ for every $j \in \N$. The lower
		semicontinuity and properness of $\Phi$ thus yield
		\begin{align}\label{eq:conditions_8}
			-\infty < \Phi(x^\infty) \leq \liminf_{j \to + \infty} \Phi(x^{k_j})
			\leq \lim_{j \to +\infty} \e^{k_j} \leq \e^1 < +\infty.
		\end{align}
		Consequently $\e^k \downarrow l \in \R$ as $k \to +\infty$, and in particular
		$\e^k \geq l$ for every $k \in \N$.

		Summing~\eqref{cond:descent} for $k = 1, \dots, N$ and telescoping, we obtain
		\begin{equation*}
			\eta_1 \sum_{k=1}^{N} \left( \norm{x^{k+1}-x^k}^2 + \nu^2_k \right)
			\leq \e^1 - \e^{N+1} \leq \e^1 - l,
		\end{equation*}
		and since the right-hand side does not depend on $N$, letting $N \to +\infty$ gives
		\begin{equation*}
			\sum_{k=1}^{+\infty} \left( \norm{x^{k+1}-x^k}^2 + \nu^2_k \right) < +\infty,
		\end{equation*}
		which implies that $\nu_k \to 0$ and
		$\|x^{k+1}-x^k\| \to 0$ as $k \to +\infty$.
		Since we have already established that
		$\Phi(x^k)+\frac12\nu_k^2 \to l$, it follows that
		$\Phi(x^k) \to l$.
		Finally, Lemma~\ref{lem:nu}-item\ref{lem:nu_iii} gives
		\[
		\norm{y^{k+1}-y^k}
		\leq
		\frac{\sigma\sqrt{\mu}}
		{(1+\mu\sigma)\sqrt{\cte\mu\sigma-1}}\,\nu_k,
		\]
		so $\norm{y^{k+1}-y^k} \to 0$ which completes the proof.
	\end{proof}

	\subsubsection{Proof of condition~\ref{cond:continuity}}

	\begin{proof}
		In this item, we assume that $(x^k)_{k \in \N}$ is bounded (Assumption~\ref{ass:bounded}), therefore, there exists a sub-sequence $(x^{k_j})_{j \in \N}$ that converges towards some $x^\infty$.

		We recall that $\bx^{k_j} =(\alpha)^{-1}(x^{k_{j}+1} - x^{k_j}) + x^{k_j}$ from~\eqref{eq:cp_relax}. By Property~\ref{pty:vanishing_steps} and the fact that $x^{k_j} \to x^\infty$, we get $\bx^{k_j} \to x^\infty$ as well. Additionally from Property~\ref{pty:vanishing_steps}  we deduce
		\begin{equation}\label{eq:conditions_9}
			\nu^2_k \to 0 \ \ \text{as} \ k \to + \infty  \  \implies \  \Phi(x^k) \to l \ \ \text{as} \ k \to + \infty.
		\end{equation}
		We split the proof into two steps. We first show that the sequence
		$(\bx^k)_{k\in\N}$ given by~\eqref{eq:cp_primal} satisfies~\eqref{cond:continuity},
		and then use this to show that the sequence $(x^k)_{k\in\N}$ given
		by~\eqref{eq:cp_relax} satisfies~\eqref{cond:continuity} as well. The second step also covers the case $\alpha=1$.

		\paragraph{Step 1: The sequence $(\bx^k)_{k \in \N}$ given by~\eqref{eq:cp_primal} verifies condition~\eqref{cond:continuity}. \\}

		We have to show that  $ \limsup_{j \to +\infty} \Phi(\bar{x}^{k_j})\leq \Phi(x^\infty)$. Recalling  that $\Phi(x) = g(x) + f(Ax)$ and $f$ is continuous since $\nabla f$ is $1/\mu$-Lipschitz, one has
		\begin{equation*}
			\limsup_{j \to +\infty} \Phi(\bar{x}^{k_j}) = \limsup_{j \to +\infty} g(\bx^{k_j}) +  f(Ax^{\infty}).
		\end{equation*}
		Hence, it remains to prove that $\limsup_{j \to +\infty} g(\bx^{k_j}) \leq g(x^{\infty})$. To this end, we recall that the primal step~\eqref{eq:cp_primal} can be written as
		\begin{equation*}
			\bx^{k_j} = \operatorname{argmin}_{x \in \R^d} \left( g(x) + \langle Ax, y^{k_{j}+1}_{\theta} \rangle + \frac{1}{2\tau}\norm{x-x^{k_{j}}}^2 \right),
		\end{equation*}
		which implies
		\begin{equation*}
			g(\bx^{k_j}) + \langle A \bx^{k_j}, y^{k_{j}+1}_{\theta} \rangle + \frac{1}{2\tau}\norm{\bx^{k_j} - x^{k_{j}}}^2 \leq g(x^{\infty}) + \langle A x^{\infty}, y^{k_{j}+1}_{\theta} \rangle + \frac{1}{2\tau}\norm{x^{\infty} - x^{k_{j}}}^2.
		\end{equation*}
		Then, by Cauchy-Schwarz we get
		\begin{align*}
			g(\bx^{k_j}) \leq& \ g(x^\infty) + \langle A(x^\infty - \bx^{k_j}), y^{k_{j}+1}_{\theta} \rangle + \frac{1}{2\tau} \left( \norm{x^{\infty} - x^{k_{j}}}^2 - \norm{\bx^{k_j} - x^{k_{j}}}^2 \right) \\
			\leq& \ g(x^\infty) + \frac{1}{2\tau} \left( \norm{x^{\infty} - x^{k_{j}}}^2 - \frac{1}{\alpha^2}\norm{x^{k_{j}+1} - x^{k_{j}}}^2 \right) \\
			& + \norm{A}\norm{x^\infty - \bx^{k_j}} \left( \norm{y^{k_{j}+1}} + \theta\norm{y^{k_{j}+1}-y^{k_j}} \right).
		\end{align*}
		Note that by first-order optimality conditions of the dual step~\eqref{eq:cp_dual} of Algorithm~\ref{alg:cp} we get $1/\sigma~(y^{k_j} - y^{k_j +1}) + Ax^{k_j} \in \partial f^*(y^{k_j +1})$ so using the inversion rule for subgradients (see Proposition~\ref{prop:inversion}), we deduce $y^{k_{j}+1} = \nabla f(Ax^{k_j} - 1/\sigma~(y^{k_{j}+1}-y^{k_j}))$. Then plugging this into the last inequality, we get
		\begin{align*}
			g(\bx^{k_j}) \leq& \ g(x^\infty) + \frac{1}{2\tau} \left( \norm{x^{\infty} - x^{k_{j}}}^2 - \frac{1}{\alpha^2}\norm{x^{k_{j}+1} - x^{k_{j}}}^2 \right) \\
			& + \norm{A}\norm{x^\infty - \bx^{k_j}} \left( \norm{\nabla f(Ax^{k_j} - 1/\sigma(y^{k_{j}+1}-y^{k_j}))} + \theta\norm{y^{k_{j}+1}-y^{k_j}} \right).
		\end{align*}

		Since $\bx^{k_j} \to x^\infty$ as $j \to +\infty$, by Property~\ref{pty:vanishing_steps} we have that $\norm{x^{k_j + 1} - x^{k_j}}$, $\norm{y^{k_j + 1}-y^{k_j}} \to 0$ as $j \to +\infty$, by definition $\theta$ and $\norm{A}$ are finite, and by continuity of $\nabla f$ we have $\nabla f(Ax^{k_j} -1/\sigma~ (y^{k_{j}+1} -y^{k_j})) \to \nabla f(A x^\infty)$ as $j \to \infty$. It follows that
		\begin{equation*}
			\limsup_{j \to +\infty} g(\bx^{k_j}) \leq g(x^{\infty}).
		\end{equation*}

		Thus, we have proved that the sequence $(\bx^k)_{k \in \N}$ given by~\eqref{eq:cp_primal} verifies the property~\eqref{cond:continuity}.

		\paragraph{Step 2: The sequence $(x^k)_{k \in \N}$ given by~\eqref{eq:cp_relax} fulfills condition~\eqref{cond:continuity}. \\}

		We extend the verification of the aforementioned condition to the relaxed sequence $(x^k)_{k \in \N}$ given by~\eqref{eq:cp_relax}. Since $\Phi$ is $\rho$-weakly convex (as $g$ is $\rho$-weakly convex and $f\circ A$ is convex), we have that
		\begin{align*}
			\Phi(x^{k_{j}+1}) &\leq (1-\alpha)\Phi(x^{k_j}) + \alpha \Phi(\bx^{k_j}) + \frac{\rho}{2}\alpha(1-\alpha)\norm{\bx^{k_j} - x^{k_j}}^2 \\
			&= (1-\alpha)\Phi(x^{k_j}) + \alpha \Phi(\bx^{k_j}) + \frac{\rho(1-\alpha)}{2\alpha}\norm{x^{k_{j}+1} - x^{k_j}}^2.
		\end{align*}
		By~\eqref{eq:conditions_9} we have that $\Phi(x^{k_j}) \to l$ as $j
		\to + \infty$ so letting $j \to \infty$ in the last inequality we deduce
		\begin{equation*}
			l \leq (1-\alpha) l + \alpha \Phi(x^{\infty}) \quad \Longleftrightarrow \quad l \leq \Phi(x^\infty).
		\end{equation*}
		Now, since $x^{k_j} \to x^\infty$ as $j \to +\infty$ and using the lower semi-continuity of $\Phi$ we deduce
		\begin{equation*}
			l \leq \Phi(x^\infty) \leq \liminf_{j \to +\infty} \Phi(x^{k_j}) = \lim_{j \to +\infty}\Phi(x^{k_j}) = l.
		\end{equation*}
		So we have that $\Phi(x^\infty) = l$ which trivially implies $\limsup_{j \to +\infty} \Phi(x^{k_j}) \leq \Phi(x^{\infty})$. Therefore, we have proved that the relaxed sequence $(x^k)_{k \in \N}$ given by~\eqref{eq:cp_relax} verifies the condition~\eqref{cond:continuity} which concludes the proof.

	\end{proof}

	\section{Proof of Proposition~\ref{prop:alpha_small}}\label{app:proof_alpha_small}

	Before starting this proof let us recall the following property for the limiting subdifferential.

	\begin{remark}[Closedness of the graph of the limiting subdifferential~\cite{bolte2014proximal}]\label{rem:closed_graph}
		Let $h: \R^d \to \bR$ be a proper, l.s.c. function and a sequence $(u^k,v^k)_{k \in \N}$ such that $(u^k,v^k) \to (u^{\infty},v^{\infty})$, $v^k \in \partial h(u^k)$, and $h(u^k) \to h(u^\infty)$ as $k \to  + \infty$. Then, it follows that $v^\infty \in \partial h(u^\infty)$.
	\end{remark}

	\begin{proof} Let $x^\infty$ be a cluster point of $(x^k)_{k \in \N}$ and $(x^{k_j})_{j \in \N}$ a subsequence converging to $x^\infty$. Recall that by Proposition~\ref{prop:conditions}-item~\ref{prop:conditions_ii} there exists $\eta_2^{\alpha} > 0$ such that $\forall k \in \N$, $\exists \bxi^{k} \in \partial \Phi(\bx^{k})$ satisfying
		\begin{equation*}
			\norm{\bxi^k} \leq \eta_2^{\alpha} \left( \norm{x^k-x^{k+1}} + \nu_k\right).
		\end{equation*}
		Also recall that by Property~\ref{pty:vanishing_steps} we have that $\norm{x^{k+1} -x^k}, \nu_k \to 0$ as $k \to + \infty$. Thus, we get~$\bxi^k \to 0$ as $k \to + \infty$.

		As $\bx^{k_j}$ is obtained from the proximal step~\eqref{eq:cp_primal}, it follows  that $\bx^{k_j}$ minimizes the mapping $v \mapsto g(v) + \langle v, A^Ty^{k_j + 1}_{\theta} \rangle + 1/(2\tau)~\norm{v-x^{k_j}}^2$, so comparing its values at $\bx^{k_j}$ and at $x^\infty$ gives
		\begin{equation}\label{eq:alpha_small_1}
			g(\bx^{k_j}) \leq g(x^\infty) + \langle A^Ty^{k_j + 1}_{\theta}, x^\infty - \bx^{k_j} \rangle + \frac{1}{2\tau}\left( \norm{x^\infty - x^{k_j}}^2 - \norm{\bx^{k_j} -x^{k_j}}^2 \right).
		\end{equation}
		We have that $\norm{\bx^{k_j} - x^{k_j}} = \norm{x^{k_j +1} - x^{k_j}}/ \alpha \xrightarrow[j\to+\infty]{}0$ by Property~\ref{pty:vanishing_steps}. Since $(x^{k_j})_j$ converges to $x^\infty$, $\bx^{k_j}$ also converges to $x^\infty$.
		Moreover, $y^{k_j+1} = \nabla f(Ax^{k_j} - (y^{k_j+1}-y^{k_j})/\sigma)$ (see the proof of Proposition~\ref{prop:conditions}-item~\ref{prop:conditions_ii}) converges to $\nabla f(Ax^\infty)$, since $\nabla f$ is continuous and $\norm{y^{k_j+1}-y^{k_j}} \to 0$ by Property~\ref{pty:vanishing_steps}. Hence, since $y^{k_j+1}_{\theta} = y^{k_j+1} + \theta(y^{k_j+1}-y^{k_j})$ by~\eqref{eq:cp_extrap}, $(y^{k_j+1}_{\theta})_{j \in \N}$ is bounded and the inner product in~\eqref{eq:alpha_small_1} tends to $0$. Letting $j \to +\infty$ in~\eqref{eq:alpha_small_1} and using the lower semicontinuity of $g$, we deduce that
		\begin{gather*}
			\limsup_{j \to +\infty} g(\bx^{k_j}) \leq g(x^\infty) \leq \liminf_{j \to +\infty} g(\bx^{k_j}) \implies g(\bx^{k_j}) \underset{j \to +\infty}{\to}  g(x^\infty).
		\end{gather*}
		Since $f \circ A$ is continuous, we get $\Phi(\bx^{k_j}) = g(\bx^{k_j}) + f(A\bx^{k_j}) \to \Phi(x^\infty) = g(x^\infty) + f(A x^\infty)$ as $j \to +\infty$.
			So we can apply the closedness of the graph argument (Remark~\ref{rem:closed_graph}): we have showed that  as $j \to + \infty$, $(\bx^{k_j}, \bxi^{k_j}) \to (x^\infty, 0)$, and $\bxi^{k_j} \in \partial \Phi(\bx^{k_j})$ and  $\Phi(\bx^{k_j}) \to \Phi(x^\infty)$ so we conclude that $0 \in \partial \Phi(x^\infty)$.

	\end{proof}

	\section{Computation details for the optimal $\cte$ value}\label{app:omega}
	In this appendix, we give the full details of the computation of the infimum appearing in
	\begin{equation}\label{eq:omega}
		\alpha\tau\sigma \norm{A}^2 \inf_{\cte > \frac{1}{\mu\sigma}} \left( \cte + \frac{(\cte - \theta)^2}{ (2 + \mu\sigma)(\cte \mu\sigma-1)} \right) < 2 - (2-\alpha)\tau\rho.
	\end{equation}
	Setting the derivative to zero shows that, for $\theta \neq 1/(\mu\sigma)$, the mapping
	$\cte \mapsto \cte + (\cte-\theta)^2/\bigl((2+\mu\sigma)(\cte\mu\sigma-1)\bigr)$ attains its minimum on $(1/(\mu\sigma), +\infty)$ at
	$\cte^* = \frac{1}{\mu\sigma}\bigl(1+\frac{\lvert\theta\mu\sigma-1\rvert}{1+\mu\sigma}\bigr)$. We therefore distinguish the following three cases.
	\begin{enumerate}[leftmargin=*, align=left]
		\item[Case 1: $\theta < 1/(\mu\sigma)$.] In this case,
		\begin{equation*}
			\cte^* = \frac{1}{\mu\sigma}\left( 1 + \frac{1 - \theta\mu\sigma}{1+\mu\sigma} \right) = \frac{2 + \mu\sigma(1-\theta)}{\mu\sigma(1+\mu\sigma)}.
		\end{equation*}
		Hence, the infimum in~\eqref{eq:omega} is
		\begin{equation*}
			\cte^* + \frac{(\cte^* - \theta)^2}{ (2 + \mu\sigma)(\cte^* \mu\sigma-1)}  =  \frac{2 + \mu\sigma(1-\theta)}{\mu\sigma(1+\mu\sigma)} + \frac{(1-\theta\mu\sigma)(2+\mu\sigma)}{(\mu\sigma)^2(1+\mu\sigma)} = \frac{2 + \mu\sigma - 2\theta\mu\sigma}{(\mu\sigma)^2}.
		\end{equation*}
		Consequently, the step-size rule in this case reads
		\begin{equation*}
			\alpha\tau\norm{A}^2\,\frac{2+\mu\sigma-2\theta\mu\sigma}{\mu^2\sigma} < 2-(2-\alpha)\tau\rho.
		\end{equation*}

		\item[Case 2: $\theta > 1/(\mu\sigma)$.] In this case,
		\begin{equation*}
			\cte^* = \frac{1}{\mu\sigma}\left( 1 + \frac{\theta\mu\sigma - 1}{1+\mu\sigma} \right) = \frac{\theta + 1}{1 + \mu\sigma}.
		\end{equation*}
		Hence, the infimum in~\eqref{eq:omega} is
		\begin{equation*}
			\cte^* + \frac{(\cte^* - \theta)^2}{ (2 + \mu\sigma)(\cte^* \mu\sigma-1)}  =  \frac{\theta+1}{1+\mu\sigma} + \frac{\theta\mu\sigma-1}{(2+\mu\sigma)(1+\mu\sigma)} = \frac{1+2\theta}{2+\mu\sigma}.
		\end{equation*}
		Consequently, the step-size rule in this case reads
		\begin{equation*}
			\alpha\tau\norm{A}^2\,\frac{\sigma(1+2\theta)}{2+\mu\sigma} < 2-(2-\alpha)\tau\rho.
		\end{equation*}

		\item[Case 3: $\theta = 1/(\mu\sigma)$.] This choice yields $\cte^* = 1/(\mu\sigma)$, which is not admissible, since conditions~\eqref{eq:stepsize_condition} in Theorem~\ref{thm:main} require $\cte > 1/(\mu\sigma)$. However, since the mapping $\cte \mapsto \cte + (\cte-\theta)^2/\bigl((2+\mu\sigma)(\cte\mu\sigma-1)\bigr)$ is increasing on $(1/(\mu\sigma), +\infty)$, the infimum in~\eqref{eq:omega} is given by the right-hand limit
		\begin{equation*}
			\inf_{\cte > \frac{1}{\mu\sigma}} \left( \cte + \frac{(\cte - \theta)^2}{ (2 + \mu\sigma)(\cte \mu\sigma-1)} \right) = \lim_{\cte \to \frac{1}{\mu\sigma}^+} \left( \cte + \frac{(\cte - \theta)^2}{ (2 + \mu\sigma)(\cte \mu\sigma-1)} \right).
		\end{equation*}
		The second term on the right-hand side is an indeterminate form of type $0/0$. By L'H\^opital's rule,
		\begin{equation*}
			\lim_{\cte \to \frac{1}{\mu\sigma}^+} \frac{(\cte - \theta)^2}{ (2 + \mu\sigma)(\cte \mu\sigma-1)} = \lim_{\cte \to \frac{1}{\mu\sigma}^+} \frac{2(\cte - \theta)}{ (2 + \mu\sigma)\mu\sigma} = 0,
		\end{equation*}
		and therefore
		\begin{equation*}
			\inf_{\cte > \frac{1}{\mu\sigma}} \left( \cte + \frac{(\cte - \theta)^2}{ (2 + \mu\sigma)(\cte \mu\sigma-1)} \right) = \frac{1}{\mu\sigma}.
		\end{equation*}
		Consequently, the step-size rule in this case reads
		\begin{equation*}
			\alpha\tau\norm{A}^2\,\frac{1}{\mu} < 2-(2-\alpha)\tau\rho.
		\end{equation*}
	\end{enumerate}

	\section{Failure of inf-sharpness at a unique saddle point}\label{app:inf_sharpness}

	First of all, let us introduce the inf-sharpness
	condition of~\cite{bednarczuk2026primal} in our context.
	\begin{definition}[Inf-sharpness]\label{def:inf_sharpness}
		Let $\la : \R^d \times \R^n \to \bar{\R}$ be a function with a nonempty set of saddle points $S$. We say that $\la$ satisfies the inf-sharpness condition if there exists $\eta > 0 $ such that
		\begin{equation}\label{eq:inf_sharpness}
			\inf_{(\bx,\bar{y}) \in S}\left( \la(x,\bar{y}) - \la(\bx,y) \right)\geq \eta ~ \inf_{(\bx, \bar{y}) \in S} \sqrt{\norm{x-\bx}^2 + \norm{y - \bar{y}}^2} \quad \forall (x,y)\in \R^d \times \R^n.
		\end{equation}
	\end{definition}

	Now, we recall \eqref{eq:toy_problem} corresponding to the optimization problem
	\begin{equation*}
		\min_{x \in \R} \max_{y \in \R} \ \la(x,y) := x^2(x-1)^2 + xy - y^2,
	\end{equation*}
	for which, in the context of~\eqref{eq:minmax_pb}, we identify $g(x)=x^2(x-1)^2$, $A= \id$ and $f^*(y)=y^2$,
	so that $\rho=1$ and $\mu=2$.
	The set of saddle points of $\la$ is $S= \{(0,0)\}$. Indeed, $(0,0)$ is a saddle point since
	\begin{equation*}
		\la(0,y) = -y^2 \leq 0 = \la(0,0) \leq x^2(x-1)^2 = \la(x,0).
	\end{equation*}
	It is the only one: a saddle point of the smooth function $\la$ satisfies $\nabla\la(x,y)=0$, which gives $y=x/2$ and $x(4x^2-6x+5/2)=0$, and the second factor has no real root.

	Now, let us compute the two terms involved in~\eqref{eq:inf_sharpness}:
	\begin{equation*}
		\inf_{(\bx,\bar{y}) \in S=\{(0,0)\} }\left( \la(x,\bar{y}) - \la(\bx,y) \right) = \la(x,0) - \la(0,y) = x^2(x-1)^2 + y^2
	\end{equation*}
	and
	\begin{equation*}
		\inf_{(\bx, \bar{y}) \in S=\{(0,0)\}} \sqrt{(x-0)^2 + (y - 0)^2} = \sqrt{x^2 + y^2}.
	\end{equation*}
	Then, the inf-sharpness condition (Definition~\ref{def:inf_sharpness}) requires that there exists $\eta >0 $ such that
	\begin{equation}\label{eq:inf_sharpness_2}
		\frac{x^2(x-1)^2 + y^2}{\sqrt{x^2 + y^2}} \geq \eta \quad \forall (x,y)\neq(0,0) \quad \Longleftrightarrow \quad
		\inf_{(x,y) \neq (0,0)} \frac{x^2(x-1)^2+y^2}{\sqrt{x^2 +y^2}} > 0.
	\end{equation}
	However, we get
	\begin{equation*}
		\frac{x^2(x-1)^2+y^2}{\sqrt{x^2 +y^2}} = 0
	\end{equation*}
	for $(x,y)=(1,0)$, so there does not exist any $\eta>0$ for which $\la$ fulfills~\eqref{eq:inf_sharpness}.
\end{document}